\documentclass[11pt,reqno]{amsart}
\usepackage[T1]{fontenc}
\usepackage[utf8]{inputenc}
\usepackage{lmodern}
\usepackage[a4paper,hmargin=30mm,vmargin=27mm]{geometry}
\usepackage{amsmath,amssymb,amsthm,mathtools}
\usepackage{enumitem,microtype,xcolor}
\usepackage[colorlinks=true,linkcolor=blue!50!black,citecolor=blue!50!black,urlcolor=blue!50!black]{hyperref}
\newtheorem{theorem}{Theorem}[section]
\newtheorem{proposition}[theorem]{Proposition}
\newtheorem{lemma}[theorem]{Lemma}
\newtheorem{corollary}[theorem]{Corollary}

\theoremstyle{definition}

\theoremstyle{remark}
\newtheorem{remark}[theorem]{Remark}
\numberwithin{equation}{section}
\AtBeginDocument{%
  \begingroup
    \normalfont\normalsize
    \global\normalparindent=4\fontdimen2
    \footnotesize\fontencoding{OT1}\selectfont 
  \endgroup
  \parindent=\normalparindent
  \listparindent=\normalparindent
}
\setlist{listparindent=\normalparindent}
\setlist[enumerate]{label=\textup{(\roman*)},leftmargin=2.1em}
\setlist[itemize]{leftmargin=1.8em}
\newcommand{\arx}[1]{\href{https://arxiv.org/abs/#1}{arXiv:\nolinkurl{#1}}}

\newcommand{\R}{\mathbb R}
\newcommand{\C}{\mathbb C}
\makeatletter
\@ifundefined{subjclassname@2020}
  {\@namedef{subjclassname@2020}{\textup{2020} Mathematics Subject Classification}}{}
\makeatother

\newcommand{\D}{\mathbb D}
\newcommand{\T}{\mathbb T}
\newcommand{\dd}{\,\mathrm d}
\newcommand{\pr}{\partial}
\newcommand{\F}{\mathcal F}
\newcommand{\W}{\mathcal W}
\newcommand{\K}{\mathcal K}
\newcommand{\HH}{\mathcal H}
\newcommand{\fp}{\operatorname{fp}\!}
\newcommand{\pv}{\operatorname{pv}\!}
\newcommand{\sgn}{\operatorname{sgn}}
\newcommand{\mean}[1]{\langle #1\rangle}

\newcommand{\id}{\mathrm{id}}
\newcommand{\supp}{\operatorname{supp}}
\newcommand{\dX}{\mathrm d X}
\newcommand{\im}{\operatorname{Im}}
\newcommand{\re}{\operatorname{Re}}
\allowdisplaybreaks[1]
\hypersetup{pdftitle={A smooth regular Jordan curve bounding a one-parameter family of minimal disks},
 pdfauthor={Yong Luo and Xueyuan Wan}}
\title[A one-parameter family of minimal disks]
{A smooth regular Jordan curve bounding a one-parameter family of minimal disks}

\author{Yong Luo}
\address{Yong Luo: Mathematical Sciences Research Center, Chongqing University of Technology, Chongqing 400054, China}
\email{yongluo-math@cqut.edu.cn}
\author{Xueyuan Wan}
\address{Xueyuan Wan: Mathematical Sciences Research Center, Chongqing University of Technology, Chongqing 400054, China}
\email{xwan@cqut.edu.cn}
\date{}

\begin{document}
\begin{abstract}
We construct a smooth regular Jordan curve $\Gamma$ in $\R^3$ bounding
a smooth one-parameter family of minimal disks
$X_s\colon\overline{\D}\to\R^3$ with pairwise distinct images.
Each $X_s$ maps $\pr\D$ homeomorphically onto $\Gamma$ and is an
immersion except at a fixed boundary point $p_0$, where it has a
branch point of order two. The image $X_s(p_0)$ moves with
nonvanishing velocity along a nontrivial arc of $\Gamma$.
All disks in the family have the same area, and the first Dirichlet
eigenvalue of the Jacobi operator on each parameter disk is zero.
This construction answers a question of \mbox{S.-T.~Yau} in the
setting of the classical Plateau problem and disproves the smooth
version of Nitsche's finiteness conjecture for minimal disks.
\end{abstract}
\maketitle

\section{Introduction}\label{sec:intro}

Plateau's problem asks for a minimal surface spanning a prescribed
boundary in $\mathbb R^3$. In their classical solutions, Rad\'o~\cite{Rado} and
Douglas~\cite{Douglas} parametrized the spanning surface by a
conformal harmonic map from the unit disk into $\R^3$.

More precisely, let $\Gamma\subset\R^3$ be a Jordan curve and
$\D=\{z\in\C:|z|<1\}$. A \emph{minimal disk spanning $\Gamma$}
is a map $X:\overline\D\to\R^3$ that is continuous on $\overline\D$,
of class $C^2$ in $\D$, maps $\pr\D$ homeomorphically onto $\Gamma$,
and satisfies, for $z=t+iy\in\D$,
\begin{equation}\label{eq:plateau}
 X_{tt}+X_{yy}=0,\qquad |X_t|^2=|X_y|^2,\qquad X_t\cdot X_y=0.
\end{equation}
Rad\'o and Douglas independently proved that every rectifiable
Jordan curve spans such a disk. The solutions they constructed
minimize area among all disks with the same boundary
\cite{RadoArea,Douglas}.

Osserman~\cite{Osserman} and Gulliver~\cite{Gulliver73} showed that
least-area disks in $\R^3$ have no interior branch points.
Gulliver and Lesley~\cite{GL} excluded boundary branch points for
these disks along regular real analytic arcs of $\Gamma$.
Gao~\cite{Gao} proved that Douglas--Rad\'o minimizers spanning
regular $C^{1,\alpha}$ Jordan curves, $0<\alpha<1$, are immersed
up to the boundary (see also Guo~\cite{Guo}). Gulliver~\cite{Gulliver91}
exhibited a smooth regular Jordan curve bounding a minimal disk
with a true boundary branch point.

An immersed disk may still have self-intersections. For a smooth
regular \emph{extreme} Jordan curve, that is, one lying on the
boundary of its convex hull, Meeks and Yau~\cite[Theorem~6]{MY}
proved that every least-area disk is embedded and that two such
disks with distinct images meet only along their common boundary
(see also \cite{AS,GS,TT}). If the curve spans two minimal disks
with distinct images, it spans at least two distinct stable embedded
minimal disks~\cite[Corollary~2]{MYbridge}.

How many minimal disks can span a given curve $\Gamma$? We count
all such disks up to conformal or anticonformal reparametrization,
allowing branch points and imposing no area-minimizing condition.
Struwe~\cite{Struwe} developed a critical point theory for this
problem. For suitable boundary curves, Jost and Struwe~\cite{JS}
extended it to surfaces of varying genus and connectivity.

The geometry of $\Gamma$ can force uniqueness. By a theorem of
Rad\'o, if $\Gamma$ projects one-to-one onto the boundary of a
convex planar domain, it spans a unique minimal disk, which is a
graph~\cite[Theorem~3.1]{Bohme}. Nitsche~\cite{Nitsche} proved
uniqueness for regular real analytic Jordan curves of total
curvature at most $4\pi$. For smooth Jordan curves with this
curvature bound, Ekholm, White and Wienholtz~\cite[Theorem~3.2]{EWW}
proved that every spanning minimal disk is embedded up to the
boundary and has no branch points.

Even a slight increase in this bound allows arbitrarily many
solutions. By perturbing a doubly covered circle, B\"ohme~\cite[Theorem~4.3]{Bohme}
constructed, for every $\varepsilon>0$ and every positive integer
$m$, a real analytic Jordan curve $\Gamma_m$ of total curvature
less than $4\pi+\varepsilon$ spanning at least $m$ minimal disks.
The curve $\Gamma_m$ may depend on $m$. Can a \emph{single} smooth
regular Jordan curve span infinitely many minimal disks?

Any such curve must be exceptional. B\"ohme and
Tromba~\cite[Theorems~1 and~2]{BT77} proved that for an open dense
set of $C^\infty$ embeddings of the circle in $\R^3$ the number
of minimal disks is finite and none of the disks has a boundary
branch point.

For a given smooth regular Jordan curve, finiteness often depends
on the absence of branch points. Tomi~\cite{Tomi73} proved that
if all least-area disks are immersed, there are only finitely
many of them. He also proved finiteness of the immersed stable
disks if every spanning minimal disk has no boundary branch points
and at most simple interior branch points~\cite{Tomi77}.
Nitsche~\cite{Nitsche78} proved finiteness of \emph{all} minimal
disks if none has a branch point and the total curvature is at
most $6\pi$ (see also \cite[p.~964]{Jakob}).

Meeks and Yau~\cite[Theorem~8 and the following remark]{MYbridge}
explained how their bridge principle yields an example due to
L\'evy and Courant. Thin bridges join successively smaller copies
of a curve spanning two disks. Independent choices at each stage
give uncountably many stable minimal disks with the same boundary
(see also \cite[pp.~437--438]{MY}).

Even for curves on a sphere, smoothness at a single point can
be decisive. Koiso~\cite[Theorem~1 and Proposition~1]{Koiso}
proved that a smooth regular extreme curve bounds only finitely
many embedded stable minimal disks, each isolated among all
spanning minimal disks. Taking genus and index zero in
White's theorem~\cite[Theorem~1.3]{White} gives a Jordan curve on
the unit sphere, smooth except at one point, bounding uncountably
many embedded stable minimal disks of the same finite area.

Uncountability alone does not imply the existence of a nonconstant
path in the space of solutions. In 1982, \mbox{S.-T.~Yau}~\cite[Problem~94, p.~691]{Yau}
posed the following question.

\medskip
\noindent\textbf{Yau's question.}
\emph{Can a single smooth regular Jordan curve in $\R^3$ bound a
nontrivial continuous family of minimal disks?}
\medskip

Here $\Gamma$ is the image of a $C^\infty$ embedding of the circle.
We seek a nonconstant path of solutions modulo reparametrization,
with representatives $X_s$ varying continuously in $s$ in the
uniform norm on $\overline\D$.

Such a family would give infinitely many solutions for one fixed
smooth curve. Nitsche~\cite{Nitsche78} conjectured finiteness for
every \textquotedblleft reasonably well behaved\textquotedblright{}
simple closed curve (see Jakob~\cite[p.~963]{Jakob}). We consider
the following precise version.

\medskip
\noindent\textbf{Nitsche's finiteness conjecture (smooth version).}
\emph{Every regular $C^\infty$ Jordan curve in $\R^3$ bounds finitely
many minimal disks up to conformal or anticonformal reparametrization.}\par
\medskip

B\"ohme~\cite[before Theorem~5.1]{Bohme} stated the conjecture for
\emph{real analytic} Jordan curves. For such a curve, B\"ohme and
Tomi~\cite{BoT} proved that only finitely many area values occur.
This leaves open how many disks can have the same area. For the
case of total curvature at most $6\pi$, see
Beeson~\cite[Theorem~3.1]{Beeson85} and his comments on the
proof~\cite{BeesonNote}.

In studying finiteness for relative minima of area,
Beeson~\cite{BeesonI,BeesonII} considered a possible one-parameter
family in which the initial disk has a boundary branch point and
the disks at positive parameters are free of branch points
\cite[Theorem~6.2\textup{(iv)}]{BeesonII}.

\subsection{Main result}
We answer Yau's question affirmatively and disprove the smooth
version of Nitsche's finiteness conjecture. For a single smooth
regular Jordan curve we construct a smooth family of minimal disks
with pairwise distinct images and the same area. A boundary branch
point of order two persists throughout the family. Its position
on the parameter circle is fixed, and its image moves along the
prescribed curve.

For a solution of \eqref{eq:plateau} smooth up to the boundary,
a point $z_0$ is a \emph{branch point of order $m$} if in a
local conformal coordinate one has
\[
 X_t-iX_y=(z-z_0)^m W_X(z),\qquad m\geq 1,\qquad W_X(z_0)\ne 0,
\]
where $W_X$ is holomorphic in the interior and smooth up to the boundary.

\begin{theorem}\label{thm:main}
There exist a regular $C^\infty$ Jordan curve $\Gamma\subset\R^3$, a
point $p_0\in\pr\D$ and a smooth map
$X:[-1,1]\times\overline\D\longrightarrow\R^3$ with the following
properties. Write $X_s=X(s,\cdot)$.
\begin{enumerate}
\item Each $X_s$ is a minimal disk spanning $\Gamma$. It is an immersion
on $\overline\D\setminus\{p_0\}$ and has a branch point of order two at $p_0$.
\item The map $s\mapsto X_s(p_0)$ parametrizes a nontrivial arc of
$\Gamma$ regularly and without repetition.
\item If $s\ne s'$, then $X_s(\overline\D)\ne X_{s'}(\overline\D)$.
\end{enumerate}
\end{theorem}

The family has constant area, counted with multiplicity.
For each $s$, the normal component of $\pr_s X_s$ spans the
Dirichlet kernel of the Jacobi operator on the parameter disk.
The associated quadratic form is nonnegative
(Section~\ref{sec:conclusion}).

To see how a branch point can occur on a regular curve, choose a
local coordinate $t$ on $\pr\D$ centered at $p_0$ and a coordinate
$x$ on $\Gamma$. With suitable orientations we have
\[
 x(X_s(t))=c(s)+t^3 H_s(t),\qquad H_s(0)>0,
\]
where $c(s)=x(X_s(p_0))$ and $H_s$ is smooth. Thus the boundary
map is strictly increasing near zero even though its derivative
vanishes there.

The arc traced by $X_s(p_0)$ lies in the interior of the convex hull
of $\Gamma$. Indeed, $\Gamma$ cannot be planar. Otherwise harmonicity
would force every disk into the same plane. In complex coordinates
each $X_s$ would then be holomorphic or antiholomorphic, and the
argument principle would give the same closed Jordan region as
image, contrary to Theorem~\ref{thm:main}\textup{(iii)}. If a plane
supported the convex hull at $X_s(p_0)$, its signed distance,
chosen nonnegative on $\Gamma$, would pull back under $X_s$ to a
nonconstant harmonic function with a minimum at $p_0$. The Hopf
boundary point lemma would give a nonzero normal derivative there,
contradicting $\dX_s(p_0)=0$. In particular, $\Gamma$ is not extreme.
The presence of a boundary branch point also implies, by the
curvature bound above, that $\Gamma$ has total curvature greater
than $4\pi$.

We leave open whether all disks in such a family can be immersed up
to the boundary. Since $\Gamma$ contains a straight segment, the
real analytic case also lies beyond our construction.

\subsection{Construction of the family}
For a smooth family spanning a fixed curve, the normal velocity is
a Jacobi field with zero boundary values. To make it positive in
the interior, we start with a disk whose first Dirichlet Jacobi
eigenvalue is zero (Section~\ref{sec:disk}).

Prescribing $c=x(X_s(p_0))$ leads to two compatibility conditions
in the linearized problem, one from Green's formula and the other
from preserving the order of the branch point (Section~\ref{sec:linear}).
We meet these conditions by allowing two corrections to the
boundary. For each small $c$ we obtain a disk spanning the curve
\[
                 \gamma+a_1(c)B_1+a_2(c)B_2,
\]
where $B_1$ and $B_2$ are fixed vector fields along $\gamma$
(Section~\ref{sec:family}). The key step is to perturb $\gamma$
on a short arc, independently of $c$, so that $a_1(c)=a_2(c)=0$
for \emph{every} $c$ in an interval.

The two unknowns are the transverse components of this perturbation.
After rescaling, the cubic behavior of the boundary map at the
branch point gives rise to two fractional integrals. The model
equations assign different relative weights to these integrals,
so we can separate the unknowns. This leads to an approximate
right inverse and a convergent smoothing iteration
(Sections~\ref{sec:scaled}--\ref{sec:iteration}).

To distinguish the images, we choose a short transverse segment
that meets each disk exactly once. The normal velocity is a positive
multiple of the first eigenfunction, so the intersection point
moves strictly monotonically with $c$ (Section~\ref{sec:conclusion}).

\section{A disk with a zero first eigenvalue}\label{sec:disk}

Put $\mathbb H=\{t+iy:y>0\}$, $R_0z=-\bar z$ and
$A=\operatorname{diag}(-1,1,-1)$. For $a>0$ consider the Weierstrass data
\begin{equation}\label{eq:base}
 p(z)=a(z+z^3),\quad W=(1+p^2,-i(1-p^2),2ip),\quad
 X_*(z)=\re\int_0^z w^2W(w)\dd w.
\end{equation}
We use the complex bilinear extension of the Euclidean scalar product.
Since $W\cdot W=0$ and $W_1+iW_2=2$, the map $X_*$ satisfies
\eqref{eq:plateau} and its only branch point is zero. Its normal,
oriented by $X_{*,t}\times X_{*,y}$, is
\[
 N_*=\frac{(2\im p,2\re p,1-|p|^2)}{1+|p|^2}.
\]
In particular, it extends across zero. We have $X_*(R_0z)=AX_*(z)$
and $N_*(R_0z)=-AN_*(z)$. Denote by $e_j$ the coordinate vectors in
$\R^3$. On the real axis one has
\begin{equation}\label{eq:jets}
 X_*(t)=x(t)e_1,\quad x'(t)=t^2(1+p(t)^2),\quad
 N_{*,t}(0)=2ae_2,\quad N_{*,y}(0)=2ae_1.
\end{equation}
The Jacobi operator in the parameter plane is
\[
 J_*=-\Delta-V_*,\qquad V_*=|\nabla N_*|^2
                         =\frac{8|p'|^2}{(1+|p|^2)^2}.
\]
For a smooth bounded domain $D$, let $\lambda_1(J_*,D)$ denote the
least Dirichlet eigenvalue, with respect to Euclidean area on $D$.

We first make $\lambda_1$ vanish by scaling the domain. We then
vary its boundary at fixed $\lambda_1$ so that the restriction of \(X_*\) to \(\partial D\) is one-to-one.

\begin{lemma}\label{lem:domain}
One can choose $a>0$ and a bounded simply connected domain $D\subset
\mathbb H$ with smooth Jordan boundary, invariant under $R_0$, such that
$\pr D\cap\R=[-b_0,b_0]$ for some $b_0>0$ and
\[
 \lambda_1(J_*,D)=0,\qquad X_*|_{\pr D}\ \text{is one-to-one}.
\]
Moreover, almost every $z\in D$ is the only preimage in $\overline D$
of $X_*(z)$.
\end{lemma}

\begin{proof}
Choose a symmetric domain $D_0$ of the indicated form containing
the closed ball of radius $1/4$ about $i$, for instance a large
half-disk with the corners rounded. For $|w|\le 1$,
\[
 p(i+w/a)=-2w+O(a^{-1}),\qquad a^{-1}p'(i+w/a)=-2+O(a^{-1}).
\]
Consequently the integral of $V_*$ over $|z-i|<1/a$ is bounded below by
a positive constant independent of large $a$. Set $r=|z-i|$. Use a test
function equal to one for $r\le 1/a$, equal to
$\log(1/(4r))/\log(a/4)$ for $1/a<r<1/4$, and zero elsewhere.
Its Dirichlet integral is $2\pi/\log(a/4)$, so
$\lambda_1(J_*,D_0)<0$ for all sufficiently large $a$. We may thus
exclude the finitely many values of $a$ specified below. For fixed
$a$ and $0<s\le1$, scaling gives
\[
 s^2\lambda_1(J_*,sD_0)
     =\lambda_1(-\Delta-s^2V_*(s\,\cdot),D_0).
\]
By the Rayleigh quotient the right side is continuous down to
$s=0$, where it is positive. Choose $s$ so that $D=sD_0$ has
$\lambda_1(J_*,D)=0$.

\smallskip
\noindent\emph{Coincident images.}
Put $P(z)=z^5/5+2z^7/7+z^9/9$. Integrating \eqref{eq:base} gives
\[
 X_*=\big(\re(z^3/3+a^2P),\ \im(z^3/3-a^2P),\
                         -2a\im(z^4/4+z^6/6)\big).
\]
For $ty\ne0$ the third coordinate vanishes precisely when
\[
 F(t,y)=t^2-y^2+t^4-\tfrac{10}{3}t^2y^2+y^4=0.
\]
The polynomials $X_*^{(1)}/t$ and $X_*^{(2)}/y$ are affine in $a^2$,
with constant terms $t^2/3-y^2$ and $t^2-y^2/3$, respectively.
Neither constant term shares a factor with $F$, as one sees by
substituting its two zero lines. For each of the two polynomials,
an irreducible factor of $F$ can divide it for at most one value of
$a^2$, since otherwise it would divide the constant term. Excluding
these finitely many values makes each polynomial relatively prime
to $F$, hence their intersections with $F=0$ are finite. On the imaginary axis
$X_*^{(2)}$ is a nonzero polynomial in $y$. Since the fixed axis of
$A$ is $\R e_2$, it follows that both sets
\[
 \{z\in\mathbb H:X_*(z)\in\R e_1\},\qquad
 \{z\in\mathbb H:z\ne R_0z,\ X_*(z)=X_*(R_0z)\}
\]
are finite.

For general pairs $z\ne w$ in $\mathbb H$ with $X_*(z)=X_*(w)$,
we claim that the set of pairs lies in a countable union of smooth
embedded arcs. First, two disjoint parameter patches cannot have a
common open surface patch. Otherwise the local change of parameter
$w=w(z)$ between the two conformal immersions would be conformal or
anticonformal. Write
\[
 Z(z)=X_*^{(1)}(z)+iX_*^{(2)}(z)=z^3/3+a^2\overline{P(z)}.
\]
In the conformal case, differentiating $Z(w(z))=Z(z)$ with
respect to $z$ gives $w^2w'=z^2$. Integration and equality of
the oriented normals give
\[
                   w^3=z^3+\mathrm{const},\qquad p(w)=p(z).
\]
Thus $w-z$ is constant, and the first equality implies $w=z$.
In the anticonformal case put $v=\bar w$. Differentiating the
conjugate identity gives $v^2v'=a^2P'(z)$. The normals are
opposite, so $p(w)=-1/\overline{p(z)}$. Thus
\[
                v^3=3a^2P(z)+\mathrm{const},\qquad p(v)p(z)=-1.
\]
Substitution gives $v=-1/(a p(z))-3a^2P(z)-\mathrm{const}$.
Cubing gives an identity of rational functions on an open set,
hence everywhere they are defined. At infinity the cube has
growth of degree $27$, whereas $3a^2P(z)+\mathrm{const}$ has
degree $9$.

Near a coincident pair, choose disjoint neighborhoods on which
$X_*$ is an embedding. Let $g$ be a real analytic defining function
for the second image near the common point, and shrink the first
neighborhood so that $f=g\circ X_*$ is defined there. By the
preceding argument $f$ vanishes on no open set. At each zero of
$f$, some derivative of least positive order is nonzero. Deleting
one differentiation gives a derivative (possibly $f$ itself) that
vanishes there with nonzero gradient. The regular zero sets of
these countably many derivatives are covered by countably many
smooth arcs. Lift the arcs to graphs $(z,w(z))$ using the local
inverse of the second embedding, extended smoothly off the image.
A countable subcover of the pair neighborhoods proves the claim.
In particular, the first projection of the coincident pairs has
planar measure zero.

\smallskip
\noindent\emph{Choice of the boundary.}
Parametrize the open arc $\pr D\cap\mathbb H$ by signed arc length
$\sigma$ from its midpoint. Then $u=\sigma^2$ distinguishes the
reflection orbits. Deform the arc along its original outward unit
normal by
\[
              \chi(\sigma)\sum_{\ell=0}^4 \beta_\ell u^\ell,
\]
where $\chi$ is the square of the height of the arc. It is even,
positive on the open arc, and flat at the endpoints since the
boundary is smooth and straight on the segment. Extend the
displacement by zero there. For small $\beta$ the new boundary is
smooth and embedded, and the displacement is smaller than the height
on the open arc.

Let $\psi$ be the positive first eigenfunction on the current
domain $D$, normalized by $\int_D\psi^2=1$, and let $n$ denote the
inward unit normal. For outward normal speed $h$, Hadamard's
variation formula (cf.~\cite{Grinfeld}) gives
\begin{equation}\label{eq:hadamard}
                  \dot\lambda_1=-\int_{\pr D}h\,\psi_n^2\dd\ell ,
\end{equation}
where $\dd\ell$ is arc length. Indeed, pulling back to a fixed
domain gives smooth dependence of the normalized eigenpair by
simplicity and the implicit function theorem. Differentiation at
fixed interior points gives
$(J_*-\lambda_1)\dot\psi=\dot\lambda_1\psi$, while differentiating
the zero trace along the moving boundary gives
$\dot\psi=h\psi_n$. Green's formula yields
\eqref{eq:hadamard}. The boundary point lemma gives $\psi_n>0$.
We use here and below the classical Dirichlet estimates and maximum
principle in \cite[Chs.~3, 6 and~8]{GT}.

The constant polynomial $1$ gives a strictly negative derivative in
\eqref{eq:hadamard}. The zero level of $\lambda_1$ is therefore a
smooth four-dimensional manifold near $\beta=0$. At each point of
this manifold we can prescribe the normal speeds at any two points
of the open arc in distinct reflection orbits. Indeed, if
$\nu_0,\nu_\beta$ are the original and current outward unit normals,
a polynomial $Q$ gives normal speed
$\chi(\nu_0\cdot\nu_\beta)Q(u)$, with $\nu_0\cdot\nu_\beta>0$.
After dividing the desired speeds by this positive prefactor,
interpolate at $u_1\ne u_2$. Adding a multiple of
$(u-u_1)^2(u-u_2)^2$ preserves both speeds. This polynomial has
strictly negative eigenvalue derivative by \eqref{eq:hadamard},
so a unique multiple makes the variation tangent to the level.

Let $\mathcal M$ be this local four-dimensional level manifold and
let $b_\beta(\sigma)$ denote the deformed point with original arc
parameter $\sigma$ in the open parameter interval $J$. On
\[
 \mathcal M\times\{(\sigma_1,\sigma_2)\in J^2:
                            \sigma_1^2\ne\sigma_2^2\}
\]
the map $(\beta,\sigma_1,\sigma_2)\mapsto
(b_\beta(\sigma_1),b_\beta(\sigma_2))$ is a submersion to
$\mathbb H\times\mathbb H$. Varying the arc parameters supplies
the two tangential directions in addition to the prescribed
normal components. The inverse image of each of the embedded arcs
covering the coincident pairs has dimension $6-4+1=3$ if nonempty.
By Sard's theorem its projection to $\mathcal M$ has measure zero
in local coordinates.

The one-point evaluation $(\beta,\sigma)\mapsto b_\beta(\sigma)$
is likewise a submersion. The inverse images of the two finite sets
above have dimension at most $5-2=3$, so their projections also
have measure zero. The first set accounts for intersections with
the straight part and the second for distinct reflected points,
since $b_\beta(-\sigma)=R_0b_\beta(\sigma)$. Choose $\beta$ outside
the union of these null sets. On the segment $x$ is strictly
increasing by \eqref{eq:jets}, proving boundary injectivity.

Finally $X_*(\pr D)$ has finite length, so its preimage in $D$
has planar measure zero by local inversion on immersed patches.
The interior points with another interior preimage already form
a null set by the projection argument above.
\end{proof}

Fix this $D$ and orient $\pr D$ positively. The image
$\Gamma_*=X_*(\pr D)$ is a smooth regular Jordan curve, since it is
straight near $X_*(0)$ and the parametrization is regular elsewhere.
Let $\gamma_*$ be its unit speed parametrization by signed arc
length $x$ modulo its length, with origin at $X_*(0)$. The
increasing boundary correspondence $h_*$ satisfies
\begin{equation}\label{eq:trace}
 X_*|_{\pr D}=\gamma_*(h_*),\qquad
 \gamma_*(-x)=A\gamma_*(x),\qquad h_*(t)=t^3/3+O(t^5).
\end{equation}
The expansion follows from \eqref{eq:jets} and $\gamma_*(x)=xe_1$
near zero. Fix two distinct points $q_1,q_2=R_0q_1$ on the curved
arc. We shall keep $h_*(q_1),h_*(q_2)$ fixed.

\section{The two boundary conditions}\label{sec:linear}

We shall use a round disk coordinate and the following boundary
regularity theorem.

\begin{lemma}[{\cite[Theorem~A]{BK}}]\label{lem:uniform}
If a bounded simply connected plane domain has $C^\infty$ Jordan
boundary, a conformal bijection from $\D$ to the domain and its
inverse extend smoothly to the respective closed domains.
\end{lemma}

All H\"older norms are taken up to the boundary. For integers $k\ge0$
and $0<\alpha<1$ we write $C^{k+\alpha}=C^{k,\alpha}$ and denote
the norm by $\|\cdot\|_{k,\alpha}$. On the circle let $\HH$ be the
Hilbert transform, with multiplier $-i\sgn j$ on the $j$th mode
and zero on constants. It is bounded on $C^{k,\alpha}$. To see
this for $k=0$, subtract the value at the point of evaluation in
the principal value integral with kernel
$(2\pi)^{-1}\cot((\theta-u)/2)$. For two points at distance
$0<h<\pi/4$, the integrals over the union of their $2h$ neighborhoods
are bounded by $C_\alpha h^\alpha$ times the H\"older seminorm.
On the complement the kernel difference contributes at most
$Ch\int_{2h}^\pi r^{\alpha-2}\dd r\le C_\alpha h^\alpha$ times
that seminorm. The integral of either kernel over this complement
is uniformly bounded by oddness outside radius $3h$, so changing
the subtracted value costs the same order. The initial subtraction
also bounds the supremum norm. Differentiation commutes with $\HH$.

\subsection{The normal component}
Let $X$ be a smooth solution of \eqref{eq:plateau} on $D$ with
$X_t-iX_y=z^2 W_X$ and $W_X$ close to $W$ in $C^1(\overline D)$.
The unit normal $N$ is obtained by normalizing
$\re W_X\times(-\im W_X)$. Set
\[
 V_X=|\nabla N|^2,\qquad J=-\Delta-V_X,\qquad
 J\psi=\mu\psi,\quad \psi|_{\pr D}=0,\quad
 \psi>0\ \text{in }D,\quad \int_D\psi^2=1.
\]
The first Dirichlet eigenvalue $\mu$ is simple. The second stays
uniformly positive by the variational principle, since
$V_X$ is uniformly close to $V_*$ and $\lambda_1(J_*,D)=0$.
A subscript $*$ indicates evaluation at \eqref{eq:base}.

The relation between infinitesimal conformal deformations and normal
Jacobi fields is classical. For fixed boundary see
\cite[Theorems~1.2 and~1.3]{BeesonI}, and for tangential fields at
branch points see \cite[Appendix]{BT81} and \cite[p.~18]{Beeson85}.
We need the calculation with nonhomogeneous boundary values.
A real vector field $Z$ along $X$ is infinitesimally conformal if
\begin{equation}\label{eq:linearconf}
             (X_t-iX_y)\cdot(Z_t-iZ_y)=0.
\end{equation}
In this case
\begin{equation}\label{eq:jacobi}
           \Delta Z\ \text{is normal in }D,\qquad
           J(N\cdot Z)=-N\cdot\Delta Z .
\end{equation}
In fact, applying $\pr_{\bar z}=(\pr_t+i\pr_y)/2$ to
\eqref{eq:linearconf} proves the first assertion. Put $x^1=t$,
$x^2=y$, $X_j=\pr_{x^j}X$, $\rho=|X_t|$ and
$b_{ij}=X_{ij}\cdot N$. The matrix $(b_{ij})$ is symmetric and
trace free. By \eqref{eq:linearconf} the symmetric part of
$(Z_i\cdot X_j)$ is scalar. Hence
\[
  \sum_i N_i\cdot Z_i=-\rho^{-2}\sum_{i,j} b_{ij} X_j\cdot Z_i=0,
\]
where in this calculation $N_i=\pr_{x^i}N$. The Gauss map satisfies
$\Delta N+|\nabla N|^2N=0$. Indeed, locally it has the expression
in Section~\ref{sec:disk} with
\[
                 p_X=\frac{-i(W_X)_3}{(W_X)_1+i(W_X)_2}
\]
in place of $p$. The denominator is close to $2$, and the null
identity $W_X\cdot W_X=0$ gives
$W_X=\tfrac12((W_X)_1+i(W_X)_2)(1+p_X^2,-i(1-p_X^2),2ip_X)$.
The identity for $N$ follows by differentiation. Expanding
$\Delta(N\cdot Z)$ proves \eqref{eq:jacobi}. In particular a field
satisfying \eqref{eq:linearconf} is harmonic if and only if its normal
component solves the Jacobi equation.

For a boundary field $B\in C^{2,\alpha}(\pr D,\R^3)$ write
$F_B=N\cdot B$. Define $LB$ and $\eta$ by
\begin{equation}\label{eq:aug}
 LB=\int_{\pr D} F_B\psi_n\dd\ell,\qquad
 J\eta=-(LB)\psi,\quad \eta|_{\pr D}=F_B,\quad \int_D\eta\psi=0 .
\end{equation}
Indeed, for $w$ with zero trace the augmented operator
\[
 (w,\lambda)\longmapsto
       \left(Jw+\lambda\psi,\ \int_D w\psi\right)
\]
is invertible. The second eigenvalue bound gives the inverse on
$\psi^\perp$, the last component fixes the multiple of $\psi$ in
$w$, and the remaining scalar equation determines $\lambda$.
Schauder estimates give a uniform inverse from
$C^\alpha\times\R$ to $C^{2,\alpha}\times\R$ when $V_X$ stays
in a small $C^\alpha$ neighborhood of $V_*$. Subtracting any
extension of $F_B$ thus allows us to solve for $\eta$ with the
coefficient of $\psi$ free. Green's formula
\[
       \int_D(\psi J\eta-\eta J\psi)=-\int_{\pr D}\eta\psi_n\dd\ell
\]
gives precisely \eqref{eq:aug}, including at $\mu=0$. Define
\begin{equation}\label{eq:rs}
 \begin{split}
 rB&=\eta_y(0)-N_y(0)\cdot B(0),\\
 SB&=\eta_{ty}(0)-N_{ty}(0)\cdot B(0)
                        -\frac{\psi_{ty}(0)}{\psi_y(0)}\,rB .
 \end{split}
\end{equation}
At zero $n=\pr_y$, so $\psi_y(0)>0$ by the boundary point lemma.

Suppose $Z$ is harmonic and infinitesimally conformal, $Z-B$ is
tangent to the boundary curve, $Z(0)=B(0)$, and the first and
second derivatives of $Z$ vanish at zero. Writing $\varphi=N\cdot Z$
and $m=\int_D\varphi\psi$, we obtain
\begin{equation}\label{eq:compat}
 \varphi=\eta+m\psi,\qquad LB=\mu m,\qquad
                 m=-rB/\psi_y(0),\qquad SB=0 .
\end{equation}
Indeed, $\varphi$ has trace $F_B$. Pairing $J\varphi=0$ with $\psi$
gives $LB=\mu m$, so $\varphi-m\psi$ solves \eqref{eq:aug}.
The identities $\varphi_y(0)=N_y(0)\cdot B(0)$ and
$\varphi_{ty}(0)=N_{ty}(0)\cdot B(0)$ determine $m$ and yield
$SB=0$, respectively. At $X_*$, where $\mu=0$, the two conditions
on $B$ reduce to $L_*B=S_*B=0$.

\subsection{Lifting a normal field}
The homogeneous lifting theorem in \cite[Theorem~1.3]{BeesonI}
assumes a real analytic Jordan boundary. We need a lift for smooth
boundary with prescribed data modulo tangential fields and with
the branch and two marked values fixed.

\begin{proposition}\label{prop:lift}
Let $k\ge3$ and $B\in C^{k,\alpha}(\pr D,\R^3)$ satisfy
$B_t(0)=B_{tt}(0)=0$. At $X_*$ the equations
\[
          Z|_{\pr D}=B+\gamma_*'(h_*)v,\qquad
           v(0)=v_t(0)=v_{tt}(0)=v(q_1)=v(q_2)=0
\]
have a harmonic infinitesimally conformal solution
$Z\in C^{k,\alpha}(\overline D,\R^3)$ with vanishing first and
second derivatives at zero if and only if $L_*B=S_*B=0$.
The pair $(Z,v)$ is unique and
$\|Z\|_{k,\alpha}+\|v\|_{k,\alpha}\le C_k\|B\|_{k,\alpha}$.
\end{proposition}

\begin{proof}
Necessity follows from \eqref{eq:compat}. For sufficiency omit the
subscript $*$ and assume $LB=SB=0$. The normal component is forced
to be $\varphi=\eta-(rB/\psi_y(0))\psi$, which satisfies $J\varphi=0$.
We first find $Z=\varphi N+\dX(\xi)$ with the required boundary
values modulo tangential fields, then impose the five conditions
on $v$. Here $\xi=\xi^1+i\xi^2$ represents the vector field
$\xi^1\pr_t+\xi^2\pr_y$.

In a conformal coordinate the variation of the metric is the sum
of $-2\varphi b$ and the Lie derivative of $\rho^2|dz|^2$ along
$\xi$. Subtracting the two diagonal entries and adding $2i$ times
the off-diagonal entry gives
\begin{equation}\label{eq:dbar}
 4\rho^2\pr_{\bar z}\xi=2\varphi(b_{11}-b_{22}+2ib_{12}).
\end{equation}
Here $b_{11}-b_{22}+2ib_{12}=4X_{\bar z\bar z}\cdot N$. The term
from differentiating the factor $\bar z^2$ in $2X_{\bar z}$ is
orthogonal to $N$. Thus this numerator is divisible by $\bar z^2$
and $\rho^2$ is $|z|^4$ times a positive smooth function.

Pass to a disk coordinate $\zeta$ with the branch at $1$ by
Lemma~\ref{lem:uniform}. Write $\xi$ for the coefficient of the
vector field in this coordinate and $\rho$ for the new conformal
factor. Since $z(\zeta)/(\zeta-1)$ extends smoothly and is nonzero
at $1$, we have $\rho=|\zeta-1|^2\widehat\rho$, $\widehat\rho>0$.
By the same cancellation in \eqref{eq:dbar},
$w=(\zeta-1)^2\xi$ satisfies $\pr_{\bar\zeta}w=f$, where $f$ is
a smooth multiple of $\varphi$. The factor
$2X_\zeta/(\zeta-1)^2$ is smooth, so
$\dX(\xi)=\re\big((2X_\zeta/(\zeta-1)^2)w\big)$ is regular at $1$
whenever $w$ is regular there.

On the circle the outward conormal $E=X_r/\rho$, $r=|\zeta|$,
extends smoothly across $1$ by $(\zeta-1)^2=-\zeta|\zeta-1|^2$.
The conormal boundary condition becomes
\[
 B\cdot E=\rho\,\re(\xi/\zeta)
               =\widehat\rho\,\im\big(w/(i\zeta^2)\big).
\]
Solve $\Delta v_0=4f$ with zero Dirichlet data and put
$w_0=\pr_\zeta v_0$. Then $\pr_{\bar\zeta}w_0=f$. Take
$w=w_0+i\zeta^2 H$, where $H$ is holomorphic with
\[
 \im H|_{\pr\D}=(B\cdot E)/\widehat\rho-\im(w_0/(i\zeta^2)),
 \qquad \re H(0)=0.
\]
The Dirichlet estimate bounds $\|w_0\|_{k+1,\alpha}$ by
$C_k\|\varphi\|_{k,\alpha}$. Harmonic extension and the Hilbert
transform give $H$ and the bound
\[
 \|w\|_{k,\alpha}\le C_k(\|\varphi\|_{k,\alpha}+\|B\|_{k,\alpha})
                  \le C'_k\|B\|_{k,\alpha},
\]
using \eqref{eq:aug}, \eqref{eq:rs} and the Dirichlet estimates.
The same bound holds for $Z$, whose normal and conormal components
agree with those of $B$ up to and including the branch. Thus
$Z-B=\gamma_*'(h_*)v$ on the boundary, with the same bound for $v$.

It remains to determine the homogeneous corrections. With the
normal component fixed, the difference of two lifts is $\dX(\xi)$
with $\xi$ holomorphic by \eqref{eq:dbar} and tangent to the
parameter boundary away from the branch. In an upper half-plane
coordinate $\omega$ taking the branch to zero and neither mark to
infinity, its coefficient is real on $\R\setminus\{0\}$. Schwarz
reflection extends it across this set. Boundedness of $\dX(\xi)$
gives growth $O(|\omega|^{-2})$ at the branch, and regularity in
the coordinate $1/\omega$ gives growth $O(|\omega|^2)$ at infinity.
Hence the coefficient is $\omega^{-2}P(\omega)$ for a real
polynomial $P$ of degree at most four. Conversely every such $P$
is admissible, since the double zero of $\dX$ cancels the pole.
Let $v_P$ be its boundary coefficient relative to $\gamma_*'(h_*)$.
Near zero and at both marks, $v_P$ is $P$ times a smooth
nonvanishing factor, since the boundary speed has a double zero
at the branch and is positive elsewhere. Thus the map
\[
 P\longmapsto (v_P(0),v_P'(0),v_P''(0),v_P(q_1),v_P(q_2))
\]
from real polynomials of degree at most four to $\R^5$ has trivial
kernel, since a polynomial in the kernel has five zeros counted with
multiplicity. It is thus an isomorphism with bounded inverse. Applying
it to the negatives of the corresponding data of the particular
solution enforces all five conditions. The correction obeys the same
norm bound, since its coefficients depend linearly on these five
data and the correction space is finite dimensional.

Now $Z(0)=B(0)$ and $Z_t(0)=Z_{tt}(0)=0$. The choice of
$\varphi$ gives $N\cdot Z_y=0$ at zero. Dividing
\eqref{eq:linearconf} by $z^2$ in $D$ and passing to the boundary
gives $W\cdot(Z_t-iZ_y)=0$ there. Since $\re W$ and $\im W$
span the tangent plane, $Z_y(0)=0$. Similarly $SB=0$ gives
$N\cdot Z_{ty}=0$ at zero, and differentiating the divided
identity in $t$ gives $Z_{ty}(0)=0$. By \eqref{eq:jacobi}, $Z$ is
harmonic in $D$, so $Z_{yy}(0)=0$ as well. Uniqueness follows
from the forced normal component and the polynomial isomorphism.
\end{proof}

\subsection{Two changes of the curve}
To select two boundary variations, we identify the singular terms
in \eqref{eq:rs}. For smooth $F_B$ supported in a fixed small
interval about zero on the straight part, we have
\begin{equation}\label{eq:kernels}
 \begin{split}
 \eta_y(0)&=\frac1\pi\fp\int_\R \frac{F_B(t)}{t^2}\dd t+E_1(F_B),\\
 \eta_{ty}(0)&=\frac2\pi\fp\int_\R \frac{F_B(t)}{t^3}\dd t+E_2(F_B),\\
 |E_1(F_B)|+|E_2(F_B)|&\le C_\beta\|F_B\|_{0,\beta}\qquad(0<\beta<1).
 \end{split}
\end{equation}
The finite parts $\fp\,t^{-2}$ and $\fp\,t^{-3}$ are
$-(\pv\,t^{-1})'$ and $\tfrac12(\pv\,t^{-1})''$, respectively,
where $\pv$ denotes symmetric principal value. Indeed the
half-plane Poisson kernel $P_y(t)=y/(\pi(t^2+y^2))$ satisfies
\[
 \pr_y P_y(t)=-\pi^{-1}\pr_t\big(t/(t^2+y^2)\big).
\]
Thus $\pr_yP_y$ and $\pr_t\pr_yP_y$ tend in distributions to
$\pi^{-1}\fp\,t^{-2}$ and $-2\pi^{-1}\fp\,t^{-3}$. Convolution
at zero changes the sign of the odd kernel, giving the two finite
parts in \eqref{eq:kernels}. The derivatives $D_1=\pr_y$ and
$D_2=\pr_t\pr_y$ at zero of the harmonic extension $H_D F_B$
differ from their half-plane counterparts by integrals against
smooth kernels $k_i$. Indeed, the difference of the extensions
vanishes on the straight segment. Elsewhere its boundary data are
given by a smooth kernel since the support stays away from the
ends of the segment.

For any $F\in C^\beta$ supported in this interval, solve
\[
 Jw+\lambda\psi=V_X H_DF,\qquad w|_{\pr D}=0,\qquad
 \int_Dw\psi=-\int_D(H_DF)\psi
\]
and put
\[
 E_i(F)=D_iw(0)+\int k_i(t)F(t)\dd t.
\]
For $F=F_B$ we have $w=\eta-H_DF_B$ by \eqref{eq:aug}. Harmonic
extension is bounded on $C^\beta$, so the augmented inverse gives
$\|w\|_{2,\beta}\le C_\beta\|F\|_{0,\beta}$ when $V_X$ stays in a
small $C^\beta$ neighborhood of $V_*$. This proves
\eqref{eq:kernels} and defines its remainders on the full space
of $C^\beta$ data supported in the interval.

For a field on the curve set $(\mathcal R B)(x)=AB(-x)$.
At the reference disk, reflection replaces $F_{B(h_*)}$ by
$-F_{B(h_*)}\circ R_0$, hence $\eta$ by $-\eta\circ R_0$ since
$\psi_*$ is even in $t$. Thus $L_*$ changes sign and $S_*$ is
unchanged. We choose smooth fields $B_1,B_2$ supported on the
straight part away from zero with
\begin{equation}\label{eq:choices}
 \mathcal R B_1=-B_1,\quad \mathcal R B_2=B_2,\qquad
 \begin{pmatrix} L_*\\S_*\end{pmatrix}
       \big(B_1(h_*),B_2(h_*)\big)=\mathrm{Id}_{2}.
\end{equation}
Indeed, since $h_*'>0$ away from zero, we can prescribe
$B_1(h_*)$ as a nonzero nonnegative even bump times $N_*$ on
this part. Then $L_*(B_1(h_*))>0$. Prescribe $B_2(h_*)$ as
$N_*$ times $\omega(t/\delta)-\omega(-t/\delta)$, where
$0\le\omega\in C^\infty_c((1,2))$ is nonzero. Since
$\psi_{*,ty}(0)=0$, \eqref{eq:kernels} gives
\[
 S_*(B_2(h_*))=\frac{4}{\pi\delta^2}
       \int_1^2 \omega(r) r^{-3}\dd r+O(\delta^{-\beta}).
\]
Reflection makes both off-diagonal entries zero. For small
$\delta>0$ we can therefore normalize as in \eqref{eq:choices}.

\section{Prescribing the image of the branch point}\label{sec:family}

We first allow two auxiliary changes of the boundary. For a curve
$\gamma$ parametrized on the same circle as $\gamma_*$ set
$G=\gamma+a_1B_1+a_2B_2$. Given $c$ near zero, we seek a minimal
disk $X$ with a branch of order two at zero, a boundary
correspondence $h$, and coefficients $a_1,a_2$ satisfying
\begin{equation}\label{eq:boundary}
 \begin{split}
 X|_{\pr D}&=G(h),\qquad h(0)=c,\qquad h_t(0)=h_{tt}(0)=0,\\
 h(q_1)&=h_*(q_1),\qquad h(q_2)=h_*(q_2).
 \end{split}
\end{equation}
We take differences of nearby circle-valued maps using the small
real lift. Write $h=h_*+c\kappa+v$, where $\kappa$ is smooth,
invariant under $R_0$, equal to one near zero and zero near the
marks. Thus $v$ satisfies the homogeneous conditions in
Proposition~\ref{prop:lift}. Our eventual goal is to choose
$\gamma$ so that $a_1=a_2=0$ for a whole interval of $c$.

\subsection{Coordinates for the disks}
We use the quadratic form of the Weierstrass representation
(cf.~\cite{KS}). Let $Z\in C^{k,\alpha}(\overline D,\R^3)$ be
harmonic and infinitesimally conformal along $X_*$, with all first and
second derivatives zero at the origin. These fields form a closed real
linear space. Write
\[
 Z_t-iZ_y=z^2U,\qquad W\cdot U=0,\qquad
 \W(r,s)=(r^2+s^2,-i(r^2-s^2),2irs).
\]
Here $U$ is holomorphic in $D$ and belongs to
$C^{k-3,\alpha}(\overline D)$ by Taylor division at zero for $k\ge3$. Set
\[
           \alpha_1=(U_1+iU_2)/4,\qquad
           \beta_1=U_3/(2i)-p\alpha_1 .
\]
Then $D\W_{(1,p)}(\alpha_1,\beta_1)=U$. Indeed the sum of the first
component and $i$ times the second, and the third component, agree.
The remaining combination is determined by orthogonality to $W$ since
$W_1+iW_2=2$. Define $X=X(Z)$ by
\begin{equation}\label{eq:chart}
 \begin{split}
 X(0)&=X_*(0)+Z(0),\\
 X_t-iX_y&=z^2\W(1+\alpha_1,p+\beta_1)
          =z^2\big(W+U+\W(\alpha_1,\beta_1)\big).
 \end{split}
\end{equation}
Integrate on the simply connected domain and take real parts.
The null identity $\W\cdot\W=0$ gives \eqref{eq:plateau}, and
the differential of $Z\mapsto X(Z)$ at zero is the identity.
For $Z$ small in $C^{3,\alpha}$ we have $|\alpha_1|<1/2$.
Since $\W_1(r,s)+i\W_2(r,s)=2r^2$, the factor multiplying
$z^2$ never vanishes. Thus zero is the only branch point and
its order is exactly two.

The quadratic term in \eqref{eq:chart} costs no derivatives.
For holomorphic $f,g$ vanishing to order at least two at the origin
and $l\ge2$ we have
\begin{equation}\label{eq:division}
 \|fg/z^2\|_{l,\alpha}\le C_l\big(
 \|f\|_{2,\alpha}\|g\|_{l,\alpha}+
 \|g\|_{2,\alpha}\|f\|_{l,\alpha}\big).
\end{equation}
On the straight part write $f=t^2 f_2$. Taylor's formula gives
$f_2(t)=\int_0^1(1-r)f''(rt)\dd r$. In the $l$th derivative of
$f_2g$, the terms $f_2^{(j)}g^{(l-j)}$ with $j\le l-2$ have
$C^\alpha$ norm at most $C_l\|f\|_{j+2,\alpha}\|g\|_{l-j,\alpha}$.
For $l>2$ the two interpolation exponents above order two are
$j/(l-2)$ and $(l-j-2)/(l-2)$. They sum to one, giving the
required bound. For $l=2$ the term $j=0$ already has this bound.
For the last two terms use
\[
 \begin{split}
 t f_2^{(l-1)}&=(f/t)^{(l-1)}-(l-1)f_2^{(l-2)},\\
 t^2 f_2^{(l)}&=f^{(l)}-2lt f_2^{(l-1)}-l(l-1)f_2^{(l-2)} .
 \end{split}
\]
Multiply these by $g'/t$ and $g/t^2$, respectively. Taylor division
now bounds both products in $C^\alpha$ as in \eqref{eq:division}.
The derivatives computed off zero extend across zero. The
same formulas at each lower order give matching one-sided limits
(for the first derivative use $f,g=O(t^2)$ and $f',g'=O(t)$),
and integration identifies the extended derivatives. Away from zero
ordinary multiplication suffices. Harmonic extension proves
\eqref{eq:division} on $\overline D$. Applying it with $l=k-1$ to
$z^2\alpha_1,z^2\beta_1$ shows that \eqref{eq:chart} is smooth in
$C^{k,\alpha}$.

\subsection{The symmetric family}
For $\gamma=\gamma_*$ the residual $X(Z)|_{\pr D}-G(h)$ is smooth
in $(c,Z,v,a_1,a_2)$ in $C^{k,\alpha}$ because the outer functions
in the compositions are smooth. Its first two boundary derivatives
vanish at zero. At the origin the differential in the four unknowns is
\[
       (Z,v,d_1,d_2)\longmapsto
       Z|_{\pr D}-\gamma_*'(h_*)v-\sum_{j=1}^2 d_jB_j(h_*).
\]
For a right side $B$ in the subspace with these two vanishing
derivatives, \eqref{eq:choices} forces $d_1=-L_*B$, $d_2=-S_*B$.
With these choices $B+\sum d_jB_j(h_*)$ satisfies both conditions
of Proposition~\ref{prop:lift}, which gives a unique $(Z,v)$
with a bounded solution operator. The implicit function theorem
therefore gives a solution, denoted by a superscript $0$, smooth
in $c$ near zero. For $k=3,4,5$ the solutions agree by uniqueness
on a common interval. We work on a smaller closed interval, where
all $c$ derivatives are bounded in these three spaces.

The map $X\mapsto AX\circ R_0$ preserves \eqref{eq:chart}. In fact
\[
 -A\overline{\W(r,s)}=\W(\bar r,-\bar s),\qquad
 p(R_0z)=-\overline{p(z)} .
\]
The reflected boundary parameter is $-h\circ R_0$ and the marks
are interchanged. By \eqref{eq:choices} the reflected solution
has parameter $-c$ and coefficients $(-a_1^0(c),a_2^0(c))$.
Uniqueness gives oddness of $a_1^0$ and evenness of $a_2^0$.
Differentiating \eqref{eq:boundary} at $c=0$ and applying Green's
formula to the normal component gives
$0=\sum_j (a_j^0)'(0)L_*(B_j(h_*))=(a_1^0)'(0)$. Therefore
\begin{equation}\label{eq:parity}
             a_1^0(c)=c^3 b_1(c),\qquad a_2^0(c)=c^2 b_2(c)
\end{equation}
for smooth $b_1,b_2$. The normal velocity at $c=0$ has zero trace,
and by simplicity it is $m_*\psi_*$. The velocity itself is $e_1$
at zero and its first derivatives there vanish. Differentiating the
normal component in $y$ and using \eqref{eq:jets} gives
\begin{equation}\label{eq:velocity}
 N_*\cdot\left.\pr_c X^0\right|_{c=0}=m_*\psi_*,
             \qquad m_*=\frac{2a}{\psi_{*,y}(0)}>0 .
\end{equation}

\subsection{A change on a short arc}
We reserve $s$ for the rescaled parameter and set
\[
 I=[-1,1],\quad I^+=[-3,3],\quad \T=\R/8\mathbb Z,\quad
 c=\tau^3s,\quad 0<\tau<1 .
\]
The auxiliary family will be defined on $I^+$, whereas we solve the
two equations only on $I$. For $u=(f,g)\in C^\infty(\T,\R^2)$
extend $f,g$ periodically to $\R$. Fix a smooth cutoff $\chi$
equal to one on $[-1,1]$ and supported in $(-2,2)$. Write
$\chi_R(x)=\chi(x/R)$ with $R>4$ to be fixed in
Section~\ref{sec:inverse}. Let
\begin{equation}\label{eq:powers}
       p_1=27/4,\qquad \alpha=1/3,\qquad
       d=p_1-3-\alpha=41/12 .
\end{equation}
In the straight coordinate patch change the curve to
\begin{equation}\label{eq:profiles}
 \gamma(x)=\gamma_*(x)+\chi_R(x/\tau^3)
       \big(0,\tau^{p_1}g(x/\tau^3),\tau^{p_1+1}f(x/\tau^3)\big).
\end{equation}
For fixed $R$ and small $\tau$ the perturbation vanishes outside the
patch and misses the supports of $B_1,B_2$. At $t=\tau Q$ for bounded
$Q$, the second component of $N_*$ is $2a\tau Q+O(\tau^3)$ and the
third tends to one. Thus both changes contribute at order
$\tau^{p_1+1}$ to the normal datum. Integration in $t$ contributes
one power of $\tau$ in $L$, whereas the kernel $\dd t/t^3$ removes
two in $S$. This motivates the scaling
\begin{equation}\label{eq:target}
         \F(u)(s)=\big(\tau^{-p_1-2}a_1,\ \tau^{1-p_1}a_2\big)=0
                       \quad(s\in I).
\end{equation}
At $u=0$, \eqref{eq:parity} gives powers
$9-p_1-2=6+1-p_1=7-p_1$ in the two rows. Hence
$\|\F(0)\|_{C^j(I)}=O_j(\tau^{7-p_1})$ for each fixed $j$.
We chose $p_1<7$ to make this error small and $d>3$ to allow
one differentiation in $c$.

\subsection{Uniform estimates}\label{sec:estimates}
For a function on either interval or on $\T$, $|u|_j$ denotes its
$C^j$ norm, including lower derivatives. Constants may depend on
$R$ and the fixed coordinates. On $|u|_b\le1$, for a fixed positive
integer $b$, we call a bound at order $j$ \emph{tame} if it has
one of the following forms
\begin{equation}\label{eq:tame}
 \begin{split}
 T_j(u)&=C_j(1+|u|_{j+b}),\\
 T_j(u;v)&=C_j\big(|v|_{j+b}+(1+|u|_{j+b})|v|_b\big),\\
 T_j(u;v,w)&=C_j\big(|v|_{j+b}|w|_b+|w|_{j+b}|v|_b
                        +(1+|u|_{j+b})|v|_b|w|_b\big),
 \end{split}
\end{equation}
for zero, one or two additional inputs, respectively. The constants
$C_j$ are independent of $\tau$ and may change from line to line.
The index $b$ is independent of $j$ and may be increased a fixed
finite number of times.
We write $O_{\rm t}(\tau^\sigma)$ for a quantity
whose $j$th parameter derivative in the norm in question is bounded by
$\tau^\sigma T_j$, with the appropriate inputs. In expressions
such as $\|Y\|_{k,\alpha}=O_{\rm t}(\tau^\sigma)$ we differentiate
$Y$ before taking the norm. Fixed extra spatial derivatives can
be absorbed by increasing $b$.

Here and below we use the interpolation inequality
$|u|_{l+r}\le C|u|_l^{1-r/m}|u|_{l+m}^{r/m}$ for $0\le r\le m$,
$m>0$, and its H\"older version (see \cite[Part~II]{Hamilton}).
Thus in a product with derivative counts $r_i$ and $\sum r_i\le j$
one high norm suffices. In a composition with $q$ differentiated
inner factors of orders $r_i\ge1$ the corresponding identity is
$(q-1)+\sum(r_i-1)=\sum r_i-1$. One interpolates above the first
order in this case. For linear inputs one can first divide by the
low norms and then restore them by homogeneity.

\begin{lemma}\label{lem:uniformest}
Fix $R$ and take $b=11$. For all sufficiently small $\tau>0$ and
smooth $u$ with $|u|_b\le1$, \eqref{eq:boundary} with
\eqref{eq:profiles} has a solution smooth jointly in $s\in I^+$
and the disk variables up to the boundary. For each $s$, $h$ is
a degree-one homeomorphism with positive derivative off zero,
and $X$ is immersed on $\overline D\setminus\{0\}$ with a branch
point of order two at zero.

Let $\delta$ denote the difference from the superscript $0$
solution at the same $c$.
For $j\ge0$ and $3\le k\le5$,
\begin{equation}\label{eq:low}
 \|\pr_s^j\delta(X,h,a_1,a_2)\|_{k,\alpha}
           \le C_j\tau^{p_1-k-\alpha}(1+|u|_{j+b}).
\end{equation}
On the boundary, for all $j,k\ge0$,
\begin{equation}\label{eq:high}
 \left\|\pr_s^j\pr_t^k
        \delta\left(N,\frac{h-c}{t^3}\right)\right\|_{0,\alpha}
     \le C_{j,k}\tau^{d-k}(1+|u|_{j+k+b}).
\end{equation}
The quotient is taken only near zero. For $N$ one uses any fixed
smooth boundary coordinates. The same estimates hold for one
differentiation in $u$ in the linear sense of \eqref{eq:tame}.
\end{lemma}

\begin{proof}
The high derivatives of $\gamma$ need not remain bounded as
$\tau\to0$. We solve first in a weighted norm and then use
conformality on the circle to recover the higher derivatives.

\smallskip
\noindent\emph{The first five derivatives.}
In the variables of \eqref{eq:chart} use the norm
\[
        \|Y\|_\tau=\sum_{k=3}^5
             \tau^{k+\alpha-p_1}\|Y\|_{k,\alpha}
\]
for the increment $Y$ of $(Z,v,a_1,a_2)$ from the superscript $0$
solution, summing the component norms. Use the same weights on the
residual. The linearization $L_c^0$ of the unchanged boundary
equation there and its inverse are uniformly bounded at each of
the three orders by the implicit function theorem. The inverses
agree on $C^{5,\alpha}$ by uniqueness, so the weighted bounds follow
by summation. On a fixed ball $\|Y\|_\tau\le M$ the derivative of
the nonlinear remainder is $O_M(\tau^d)$ in this norm.
For example a product of two increments has one factor in
$C^{3,\alpha}$ of size $O_M(\tau^d)$ and the other in $C^{k,\alpha}$.
Estimate \eqref{eq:division} gives exactly this bound for the quadratic
term of the disk, and the product rule with integral Taylor remainder
gives it for the fixed smooth boundary functions.

On this ball $h$ is $C^3$-close to $h_*$, so it has degree one.
By \eqref{eq:trace}, $h'''\ge c_0>0$ on a fixed arc about zero,
and $h'$ stays positive on its complement. On the arc,
$h'(0)=h''(0)=0$ gives
\[
 h'(t)=t^2\int_0^1(1-r)h'''(rt)\dd r\ge c_0t^2/2 .
\]
Thus $h$ is a homeomorphism and $|h(t)-c|\ge c_0|t|^3/6$ on
the arc. Since $|c|\le3\tau^3$, the new term is supported in
$|t|\le C_R\tau$.
For a unit increment $\dot h$ in the weighted norm set $T=t/\tau$.
Then
\begin{equation}\label{eq:patch}
      \|\tau^{-3}\dot h(\tau T)\|_{C^{5,\alpha}(|T|\le C_R)}
                         \le C_R\tau^d.
\end{equation}
For orders below three integrate $\dot h'''$ from zero using the three
zero Taylor coefficients. For $3\le k\le5$ use
$\tau^{k-3}\|\dot h^{(k)}\|_\infty\le\tau^d$ and for the top
seminorm the additional factor $\tau^\alpha$. The reference
$\tau^{-3}h^0(\tau T)$ is bounded in the same space together with all
its $s$ derivatives, by Taylor's formula after subtracting $c$.
A function of $T$ supported in this patch, bounded in $C^{5,\alpha}$
and multiplied by $\tau^{p_1}$, has bounded weighted norm upon
return to $t$. Thus the added term is bounded and its derivative in
$Y$ is $O_M(\tau^d)$ by \eqref{eq:patch}. This requires no
smallness of the unscaled $C^5$ norm of $\gamma-\gamma_*$.

Write the equation as $L_c^0Y+\mathcal E(s,u,Y)=0$. Choose $M$
larger than twice the uniform bound of
$\|(L_c^0)^{-1}\mathcal E(s,u,0)\|_\tau$ and then choose $\tau$
so that $Y\mapsto -(L_c^0)^{-1}\mathcal E(s,u,Y)$ has
Lipschitz constant less than $1/2$ there. The map preserves the ball,
so the contraction principle gives the solution and \eqref{eq:low}
for $j=0$. Both choices are uniform on $|u|_{11}\le2$, leaving room
for variations. The chart variable $Z$ is $O_R(\tau^3+\tau^d)$
in $C^{3,\alpha}$ by the bound on $Y$ and smooth dependence of
$Z^0$ on $c$. Thus the nonvanishing factor in \eqref{eq:chart}
gives the asserted branch order and immersion elsewhere. Also
$G$ is an embedding for small $\tau$, since the perturbation in
\eqref{eq:profiles} is $O_R(\tau^{p_1-3})$ in $C^1$ and
$a_i=a_i^0+O_R(\tau^d)$.

\smallskip
\noindent\emph{Parameter derivatives.}
Write $u_\epsilon=u+\epsilon v$ with $|u|_{11}\le1$, $|\epsilon|\le1$
and either $v=0$ or $|v|_{11}=1$. Here $v$ denotes a profile
direction. Set $P=(s,\epsilon)$ and
\[
 M_m=1+|u|_{10+m}+|v|_{10+m}\quad(m\ge0).
\]
In particular $M_0,M_1$ are bounded. For nonnegative integers $r_i$
and $m\ge2$, interpolation between orders $11$ and $10+m$ gives
\begin{equation}\label{eq:budget4}
  \prod_{i=1}^l M_{r_i}\le C_{m,l}M_m
  \quad\text{if}\quad\sum_{i=1}^l (r_i-1)_+\le m-1,
  \qquad x_+=\max\{x,0\}.
\end{equation}
Indeed the positive interpolation exponents are
$(r_i-1)/(m-1)$. For $m=0,1$ we need only products involving
$M_0,M_1$.

For fixed $\tau,u,v$ the contraction $\Phi(P,Y)$ is smooth in
$(P,Y)$, and so is its fixed point by the implicit function theorem.
For a multi-index $\nu$ in $P$ the uniform bound is
\[
 \|\pr_P^\nu D_Y^q\Phi\|_{\mathrm{op},\tau}
     \le C_{\nu,q}M_{|\nu|+q}.
\]
Here each argument and the result carry the weighted norm.
For the added term, each differentiation costs at most one profile
derivative and the $C^{5,\alpha}$ norm at most six more. Use
\eqref{eq:patch} for the rescaled arguments. For the unchanged
terms and $(L_c^0)^{-1}$ apply the estimates at each order separately.
In differentiating $Y=\Phi(P,Y)$ put the term
$\Phi_Y\pr_P^\nu Y$ on the left. The inverse of $1-\Phi_Y$ has
norm at most two. Each remaining term at order $m=|\nu|\ge1$ has
one partial derivative of $\Phi$ with $i$ parameter derivatives and
$q$ arguments, and $q$ lower derivatives of the fixed point of orders
$j_l\ge1$, with $i+\sum_l j_l=m$. Since
\[
 (i+q-1)+\sum_{l=1}^q(j_l-1)=m-1 ,
\]
induction using \eqref{eq:budget4} gives
$\|\pr_P^\nu Y\|_\tau\le C_\nu M_m$. The product estimate
\eqref{eq:division} then gives \eqref{eq:low} with $\pr_P^\nu$
and $M_m$ on replacing $\pr_s^j$ and $1+|u|_{j+b}$.

\smallskip
\noindent\emph{Boundary regularity for fixed $\tau$.}
In the round disk coordinate write $X=\re Y_0$ for a holomorphic
primitive. On the circle $\zeta=e^{i\theta}$, with branch at $1$,
put
\[
 U_0=\frac{i\zeta Y'_0(\zeta)}{|\zeta-1|^2}
     =-\frac{i\zeta^2 Y'_0(\zeta)}{(\zeta-1)^2},\qquad
 T=\frac{G'(h)}{|G'(h)|},\quad A_h=|G'(h)|^{-1},\quad
 \re U_0=\ell T.
\]
Indeed $\ell=h_\theta|G'(h)|/|\zeta-1|^2>0$, including at the
branch by the double zero of $h_\theta$ there. The second
expression for $U_0$ extends holomorphically to the disk and
vanishes at its center. Hence $\im U_0=\HH(\ell T)$, and
conformality gives $T\cdot\HH(\ell T)=0$. Consequently
\begin{equation}\label{eq:comm}
 h_\theta=|\zeta-1|^2\ell A_h,\qquad
 \HH\ell=-\sum_{i=1}^3 T_i[\HH,T_i]\ell ,
\end{equation}
where $[\HH,f]w=\HH(fw)-f\HH w$.

Suppose $\ell,T,A_h\in C^{k-1,\alpha}$ for $k\ge3$. The first identity
gives $h$ and hence $T,A_h$ in $C^{k,\alpha}$. In the $k$th
distributional derivative of the second identity the only terms
on the right involving a derivative of $\ell$ of order $k$ are
$-T_i[\HH,T_i]\pr_\theta^k\ell$. For $f\in C^{2,\alpha}$ and
$g\in C^\alpha$ one has
\begin{equation}\label{eq:commgain4}
 \|[\HH,f]\pr_\theta g\|_{0,\alpha}
       \le C\|f\|_{2,\alpha}\|g\|_{0,\alpha}.
\end{equation}
Indeed the kernel before integration by parts is
$(f(y)-f(\theta))\cot((\theta-y)/2)/(2\pi)$.
It belongs to $C^{1,\alpha}$ jointly in $(\theta,y)$, as follows
by writing the divided difference as an integral of $f'$. Moving
the derivative onto this kernel proves \eqref{eq:commgain4} also
for distributional derivatives. With $g=\pr_\theta^{k-1}\ell$
this controls the last term of the differentiated equation.
Since $\pr_\theta^k\ell$ has mean zero, applying $-\HH$ recovers
it in $C^\alpha$. The bilinear bound \eqref{eq:commgain4}
preserves smooth parameter dependence. The induction starts with
$\ell,T,A_h\in C^{2,\alpha}$ by the $C^{5,\alpha}$ bound and
Taylor division of $Y'_0$ by $(\zeta-1)^2$. It proves smoothness
on the same parameter interval at every order, both for the
reference family and, at fixed $\tau$, for the perturbed family.

\smallskip
\noindent\emph{Uniform bounds for higher boundary derivatives.}
For $Y\in\{h,T,A_h,\ell\}$ (using local lifts for $h$) and $n=|\nu|+k$
we claim
\begin{equation}\label{eq:budget4b}
 \tau^k\|\pr_P^\nu\pr_\theta^k\delta Y\|_{0,\alpha}
                   \le C_{\nu,k}\tau^d M_n .
\end{equation}
For $k\le2$ use the parameter version of \eqref{eq:low} for $h$. For $U_0$,
Taylor division by $(\zeta-1)^2$ uses $X$ through order $k+3\le5$,
and smooth composition gives the bound for $\ell=|\re U_0|$.
For $T,A_h$ the rescaled bound \eqref{eq:patch} suffices in the
composition estimate below.

For $k\ge3$ assume \eqref{eq:budget4b} through spatial order $k-1$
for every $\nu$. We estimate $h$ first, then $T,A_h$, and finally
$\ell$. By \eqref{eq:comm}, the order-$k$ bound for $\delta h$
uses only derivatives of $\delta\ell,\delta A_h$ through order
$k-1$. On the rescaled patch put $H(r)=h(\tau r)/\tau^3$. Then
\[
 H(r)=s+\int_0^r\frac{|e^{i\tau y}-1|^2}{\tau^2}
                   \ell(\tau y) A_h(\tau y)\dd y .
\]
Thus $\|\pr_P^\nu\pr_r^kH\|_{0,\alpha}\le C_{\nu,k}M_n$,
since each angular derivative costs at most $\tau^{-1}$ and is
paired with $\tau$ from the argument. This uses only $k-1$ spatial
derivatives for $k\ge1$. For $k=0,1,2$ we may also use the low
bounds and \eqref{eq:patch} directly, since the change from $t$
to $\theta$ is fixed and smooth. The new part of $G'(h)$ is
$\tau^{p_1-3}B_\epsilon(H)$, with
$B_\epsilon=(0,(\chi_R g_\epsilon)',\tau(\chi_R f_\epsilon)')$
and $u_\epsilon=(f_\epsilon,g_\epsilon)$. In each differentiated
term the outer factor, evaluated at $H$, costs at most $M_q$ in
$C^\alpha$ when there are $q$ differentiated inner factors.
Indeed this requires profile derivatives only through order $q+2$,
also if $\pr_\epsilon$ hits the outer function directly. The orders
$r_l\ge1$ of the inner factors sum to at most $n$, so
$M_q\prod M_{r_l}\le C M_n$ by \eqref{eq:budget4} when $q\ge1$,
and $M_0$ suffices when $q=0$. Returning to the circle introduces
$\tau^{-k-\alpha}$, giving exactly
$\tau^{p_1-3-k-\alpha}=\tau^{d-k}$. There is a fixed margin around
the support in the rescaled patch. For the auxiliary fields write
\[
 a_iB_i'(h)-a_i^0B_i'(h^0)
 =(\delta a_i)B_i'(h)+a_i^0\big(B_i'(h)-B_i'(h^0)\big).
\]
The first term uses \eqref{eq:low} at order three for $\delta a_i$.
In the second term integrate $B_i''$ along the segment between
$h^0$ and $h$ in a local lift and use the order-$k$ estimate for
$\delta h$ just obtained. The same argument applies to $\gamma_*'$.
The product and chain rules therefore give \eqref{eq:budget4b}
for $G'(h)$ and hence for $T,A_h$, since $|G'(h)|$ stays bounded
away from zero.

Finally apply $\pr_P^\nu\pr_\theta^k$ to the second identity in
\eqref{eq:comm}. Whenever one angular derivative hits a tangent
factor, all derivatives of $\ell$ on the right have spatial order
at most $k-1$. We use the new order-$k$ bound for $T$, the induction
hypothesis for $\ell$, \eqref{eq:budget4} and boundedness of $\HH$.
For the remaining terms use
\eqref{eq:commgain4}. Let $i,j,l$ denote the respective numbers
of parameter derivatives falling on the outside tangent factor, the
inside tangent factor and $\ell$, with $i+j+l=|\nu|$. The three
indices on $M$ are $i,j+2,l+k-1$ and
\[
 (i-1)_+ +(j+1)+(l+k-2)\le n-1.
\]
Thus \eqref{eq:budget4} bounds the product by $C M_n$. After
weighting by $\tau^k$, changing just one of the three factors gives
powers $k+d$, $k+d-2$ and $d+1$, respectively. If both the inner
tangent factor and $\ell$ change, \eqref{eq:commgain4} uses two
angular derivatives of the former and $k-1$ of the latter, giving
\[
       \tau^k\,\tau^{d-2}\,\tau^{d-(k-1)}=\tau^{2d-1}\le\tau^d .
\]
Changing the outer factor as well gains another $\tau^d$.
Applying $-\HH$ proves \eqref{eq:budget4b} at order $k$.

Recover $U_0=\ell T+i\HH(\ell T)$ on the circle. The normalized
cross product of $\re U_0$ and $-\im U_0$ gives $N$, since the
factor relating $U_0$ to the complex derivative preserves the
orientation. Writing $h_\theta=\theta^2 E(\theta)$, we use the
identity $(h-c)/\theta^3=\int_0^1 r^2 E(r\theta)\dd r$, where
$E=|e^{i\theta}-1|^2\ell A_h/\theta^2$ is already estimated through
order $k$. Returning to $t$ gives \eqref{eq:high}. Harmonic
extension of $G(h)$ yields smoothness of $X$ on the closed disk.

Take $v=0$ for the estimates without profile differentiation.
For a nonzero direction use $v/|v|_{11}$ and differentiate in
$\epsilon$ at zero. Then $n=j+k+1$ in \eqref{eq:budget4b}, so
the factor $M_n$ after restoring homogeneity becomes
\[
       (1+|u|_{11+j+k})|v|_{11}+|v|_{11+j+k}.
\]
For \eqref{eq:low} use $m=j+1$ in the weighted estimate. Thus
$b=11$ suffices for both linear estimates.
\end{proof}

\section{Green's formula and the rescaled equations}\label{sec:scaled}

Throughout this section $X,h,a_1,a_2$ are given by
Lemma~\ref{lem:uniformest}. Put $P_i=B_i(h)$ for $i=1,2$. For a
profile variation $v=(v_1,v_2)$ let
\[
 B[v]=\chi_R(h/\tau^3)
       \big(0,\tau^{p_1}v_2(h/\tau^3),\tau^{p_1+1}v_1(h/\tau^3)\big)
\]
on the coordinate patch, and zero elsewhere. Define
\begin{equation}\label{eq:MK}
 M=\begin{pmatrix} LP_1&\tau^{-3}LP_2\\
                    \tau^3SP_1&SP_2\end{pmatrix},\qquad
 Kv=\binom{K_Lv}{K_Sv}
    =\binom{\tau^{-p_1-2}LB[v]}{\tau^{1-p_1}SB[v]},
 \qquad Uv=\tau^{-p_1}rB[v].
\end{equation}
All quantities in \eqref{eq:aug} and \eqref{eq:rs} refer to the
current disk. We first vary $c$ with the profile fixed. This
expresses the eigenvalue $\mu$ in terms of $\F'$. We then vary the
profile at fixed $c$ to relate $D\F$ to $K$. In this section the
low index $b$ may be increased by a fixed amount as in \eqref{eq:tame}.

\subsection{Variation of the branch value}

\begin{lemma}\label{lem:green}
The entries of $M$, $M^{-1}$, the scalars $rP_i$ and $\mu/\tau^3$
satisfy \eqref{eq:tame}, also after one profile differentiation.
Moreover, writing a prime for differentiation in $s$, one has
\begin{equation}\label{eq:green}
 \mu m_c=\tau^{p_1-1}\big(M_{11}\F_1'+M_{12}\F_2'\big),
 \qquad m_c=\int_D\psi\, N\cdot\pr_c X.
\end{equation}
The scalar $m_c$ is tame and converges uniformly to the positive
number $m_*$ in \eqref{eq:velocity}.
\end{lemma}

\begin{proof}
Put $A=(X_t-iX_y)/z^2$ and write $N=\mathcal N(A)$ for the
normalized cross product of Section~\ref{sec:linear}. This map is
smooth near the compact reference range. Taylor division in
\eqref{eq:low}, together with smooth dependence of $X^0$ on $c$,
gives
\[
 \|N-N_*\|_{k,\alpha}=O_{\rm t}(\tau^3+\tau^{d-k}),
 \qquad 0\le k\le2.
\]
In particular the bound for $V_X-V_*$ in $C^\alpha$ is only
$O_{\rm t}(\tau^{d-1})$. Since $M_{12}=\tau^{-3}LP_2$ and
$d-1<3$, we need a sharper estimate for $\psi_n-\psi_{*,n}$.

For this purpose set $F=\delta(X_t-iX_y)$. Near zero
\[
 F(z)=\tfrac12 F''(0)z^2+O_{\rm t}(\tau^d|z|^{2+\alpha}),\qquad
 F'(z)=F''(0)z+O_{\rm t}(\tau^d|z|^{1+\alpha})
\]
by \eqref{eq:low}. In $(F/z^2)'$ the leading terms cancel, giving
$|\nabla\delta A|=O_{\rm t}(\tau^d|z|^{\alpha-1})$. The identity
\[
 \nabla\delta N=D\mathcal N(A)\nabla\delta A
       +\big(D\mathcal N(A)-D\mathcal N(A^0)\big)\nabla A^0
\]
gives the same bound for $\nabla\delta N$ because $\delta A$ is
$O_{\rm t}(\tau^d)$ in $C^\alpha$ and $A^0$ is smooth. Off the
patch the bound is $O_{\rm t}(\tau^d)$. In
\[
 V_X-V_{X^0}=\nabla\delta N:(\nabla N+\nabla N^0)
\]
use the weighted bound on the first factor and the uniform
$C^{1,\alpha}$ bounds for the normals on the second. Since
$(1-\alpha)5/2<2$, the singular weight belongs to $L^{5/2}(D)$.
Adding $V_{X^0}-V_*=O_{\rm t}(\tau^3)$ yields
\[
          \|V_X-V_*\|_{L^{5/2}(D)}=O_{\rm t}(\tau^3).
\]
The same calculation applies after parameter derivatives, including
one profile derivative, by the product estimate after \eqref{eq:tame}.

For $r_0=5/2$, consider the map
\[
 (V,\phi,\lambda)\longmapsto
       \left((-\Delta-V-\lambda)\phi,\int_D\phi^2-1\right)
\]
from $L^{r_0}\times(W^{2,r_0}\cap W^{1,r_0}_0)\times\R$ to
$L^{r_0}\times\R$, using the Sobolev spaces on $D$. The map is
smooth since $W^{2,r_0}$ embeds in $C^1$ in dimension two.
At $(V_*,\psi_*,0)$ its differential in the last two variables is
\[
 (w,\lambda')\longmapsto
       \big(J_*w-\lambda'\psi_*,2\int_D w\psi_*\big).
\]
The column $-\psi_*$ supplies the missing range of $J_*$,
and the second entry fixes its kernel. The Dirichlet estimates
\cite[Ch.~9]{GT} give a bounded inverse. Thus the implicit function
theorem gives $\|\psi-\psi_*\|_{C^1}+|\mu|=O_{\rm t}(\tau^3)$.
The gap to the second eigenvalue identifies this branch with
the first eigenpair, with the sign fixed by $\int_D\psi\psi_*>0$.

Now $N-N_*$ and $h-h_*$ are $O_{\rm t}(\tau^3)$ in $C^\alpha$.
Using $L_*B_2(h_*)=0$ in \eqref{eq:aug}, we get
\[
 LP_2=\int_{\pr D}\big[(N\cdot P_2)\psi_n
       -(N_*\cdot B_2(h_*))\psi_{*,n}\big]\dd\ell
     =O_{\rm t}(\tau^3)
\]
also after one profile differentiation.

For $rP_i$ and $SP_i$ use the $C^{2,\alpha}$ convergence of $N$.
The normalized eigenpair map in H\"older spaces, applied with
$\|V_X-V_*\|_{0,\alpha}=O_{\rm t}(\tau^{d-1}+\tau^3)$, controls
$\psi$ in $C^{2,\alpha}$. The augmented problem \eqref{eq:aug}
with boundary data $N\cdot P_i$ gives the same regularity for
$\eta$. Both estimates admit one profile differentiation. Thus
$M_{11},M_{22}\to1$, $M_{21}\to0$ and $M_{12}$ stays bounded.
In particular $\det M\to1$, which proves the inverse bound.

At fixed $u$ we have
\[
          \pr_c X|_{\pr D}=G'(h)\pr_c h+\sum_iP_i\pr_c a_i .
\]
The first term is orthogonal to $N$ even at zero by continuity.
By \eqref{eq:jacobi}, $\phi=N\cdot\pr_c X$ satisfies $J\phi=0$.
Pairing with $\psi$ gives $-\mu m_c=-\int_{\pr D}\phi\psi_n\dd\ell$,
hence
\[
 \mu m_c=\sum_i(LP_i)\pr_c a_i,\qquad
 \pr_c a_1=\tau^{p_1-1}\F_1',\qquad
 \pr_c a_2=\tau^{p_1-4}\F_2' .
\]
This proves \eqref{eq:green}. Finally, by $\pr_c=\tau^{-3}\pr_s$
and \eqref{eq:low},
\[
 \|\pr_c(X-X^0)\|_{3,\alpha}=O_{\rm t}(\tau^{d-3}),
 \qquad d-3=5/12>0.
\]
Together with \eqref{eq:velocity} and the convergence of $N,\psi$,
this gives $m_c\to m_*>0$ uniformly on $I^+$.
\end{proof}

\subsection{A coordinate at the branch}
Write $N^{(i)}$ for the $i$th component of $N$. Put
\begin{equation}\label{eq:coordinate}
 q=\big(3(h(t)-c)\big)^{1/3},\quad t=t_s(q),\quad
 Q=q/\tau,\quad \xi=Q^3/3,\quad h/\tau^3=s+\xi .
\end{equation}
The real cube root is used. This is a smooth increasing coordinate
near the origin since $q=t(3(h-c)/t^3)^{1/3}$. Define
\[
 \begin{aligned}
 \mathfrak b(s,Q)&=t_s(\tau Q)/\tau,\qquad \Psi(s,Q)=\psi_y(t_s(\tau Q)),\\
 D_0(s,Q)&=\big(N^{(3)}(t_s(\tau Q)),\,\tau^{-1}N^{(2)}(t_s(\tau Q))\big).
 \end{aligned}
\]
The row $D_0$ acts on $(v_1,v_2)^{\mathsf T}$. Fix $L_R>0$ so
that $\chi_R(s+Q^3/3)$ is supported strictly in $(-L_R,L_R)$
for all $s\in I^+$. We first estimate the inverse on a fixed arc.
Write $q(s,t)$ for the coordinate in \eqref{eq:coordinate},
$q_*(t)$ for the reference coordinate and $t_*$ for its inverse.
Use nested intervals about zero so that $t_s$ and $t_*$ are both
defined on the smaller $q$-interval for all parameters. Indeed,
$q_*'(0)=1$, and with $D_\tau=\tau\pr_t$ we have
\[
 \|\pr_s^i D_\tau^l(q-q_*)\|_{0,\alpha}
      \le C_{i,l}\tau^3(1+|u|_{i+l+b}) .
\]
This follows from $q=t(3(h-c)/t^3)^{1/3}$, \eqref{eq:high},
$d>3$ and smooth dependence of the superscript $0$ solution on
$c=\tau^3s$. Taking $l=1$ and increasing the low index once gives
a uniform positive lower bound for $q_t$ on a small fixed arc.

Set $H=1/q_t$, $A=-q_s/(\tau q_t)$ and $f_0=t-t_*(q(s,t))$.
Implicit differentiation gives $\pr_q t_s=H$ and $\pr_s t_s=\tau A$
at $t=t_s(q)$. Thus differentiation in $q/\tau$ and differentiation
in $s$ at fixed $q$ act as $H D_\tau$ and $\pr_s+A D_\tau$,
respectively. Since $f_0(s,t_s(q))=t_s(q)-t_*(q)$,
\[
 \tau^k\pr_s^j\pr_q^k(t_s-t_*)
  =\big((\pr_s+A D_\tau)^j(H D_\tau)^k f_0\big)(s,t_s(q)).
\]
The bounds for $\pr_s^iD_\tau^l$ applied to $f_0,H,A$ have powers
$\tau^3,1,\tau^2$, respectively, allowing one extra derivative of
$q$. Every term contains $f_0$ or one of its derivatives,
and the total number of derivatives on the factors is at
most $j+k$. Interpolation and the uniform Lipschitz bound for $t_s$
therefore give, for all $j,k\ge0$,
\[
 \|\pr_s^j\pr_q^k(t_s-t_*)\|_{0,\alpha}
       \le C_{j,k}\tau^{3-k}(1+|u|_{j+k+b}) .
\]
For $u+\epsilon v$, differentiation at fixed $q$ corresponds to
$\pr_\epsilon-(q_\epsilon/(\tau q_t))D_\tau$. Counting this as one
more derivative and normalizing the direction gives the linear
version of the same estimate.

Substituting $q=\tau Q$ and dividing by $\tau$ gives on the fixed patch
\[
 \left\|\pr_s^j\pr_Q^k
 \left(\mathfrak b-\frac{t_*(\tau Q)}{\tau}\right)\right\|_{0,\alpha}
 \le C_{j,k}\tau^2(1+|u|_{j+k+b}).
\]
We claim that
\begin{equation}\label{eq:limits}
 \mathfrak b\longrightarrow Q,\quad \mathfrak b/Q\longrightarrow1,\quad
 D_0\longrightarrow(1,2aQ),\quad \Psi\longrightarrow\psi_{*,y}(0).
\end{equation}
The limits hold in each fixed $C^k$ norm on the patch, uniformly
when the required finite set of profile norms is bounded. For
each fixed number of $Q$ derivatives the estimates in $s$ are tame.

For the first limit use \eqref{eq:trace} to write
$t_*(q)=q+q^3b_*(q)$ with $b_*$ smooth. For the second use
$\mathfrak b(s,0)=0$ and
$\mathfrak b/Q=\int_0^1\mathfrak b_Q(s,rQ)\dd r$.
For the third, the reference component $N_*^{(2)}(t)$ equals
$2at+O(t^3)$ on the real axis. In the scaled variable $t/\tau$,
the changes from $N_*$ to $N^0$ and from $N^0$ to $N$ have sizes
$O_{\rm t}(\tau^3)$ and $O_{\rm t}(\tau^d)$, respectively, by
smooth dependence on $c$ and \eqref{eq:high}. Both remain small
after division by $\tau$. For the last limit we use
\begin{equation}\label{eq:psi-high}
 \|\pr_s^j(\psi-\psi^0)\|_{k+2,\alpha}
      \le C_{j,k}\tau^{d-1-k}(1+|u|_{j+k+b}).
\end{equation}
To see this, first recover the holomorphic function of
Section~\ref{sec:linear} on the boundary by the formula
\[
      p_X=\frac{N^{(2)}+iN^{(1)}}{1+N^{(3)}} .
\]
The denominator has a positive lower bound since $p$ is bounded
on $\overline D$ and $N$ is close to $N_*$. By \eqref{eq:high}
the boundary difference $p_X-p_{X^0}$ satisfies the mixed estimate
there with the power $\tau^{d-k}$. Extend the real and imaginary
parts harmonically and then form $N$ by stereographic projection.
Thus the same estimate holds for $N-N^0$ on $\overline D$.
In $V_X-V_{X^0}$ one factor is a derivative of this difference.
A product of two changed factors carries the power
$\tau^{2d-2-k}$, while a single changed factor carries
$\tau^{d-1-k}$. This gives
\[
 \|\pr_s^j(V_X-V_{X^0})\|_{k,\alpha}
       \le C_{j,k}\tau^{d-1-k}(1+|u|_{j+k+b})
\]
after increasing $b$ by a fixed amount. Apply the
zero-boundary estimate to $-\Delta(\psi-\psi^0)$, using
$(V_X+\mu)\psi-(V_{X^0}+\mu^0)\psi^0$ on the right. At $k=0$
the normalized eigenpair map of Lemma~\ref{lem:green} in H\"older
spaces gives \eqref{eq:psi-high} and the corresponding bound for
$\mu-\mu^0$. At order $k\ge1$ the right side involves at most $k$
spatial derivatives of $\psi-\psi^0$, already controlled at the
preceding step. More precisely, in
$\pr_s^j\big((V_X+\mu)(\psi-\psi^0)\big)$ a term with $r$ spatial
derivatives on the first factor costs at most
$\tau^{-r}\tau^{d-1-(k-r)}$ in $C^\alpha$. The other difference
multiplies the smooth $\psi^0$. The sums of the parameter and spatial
orders are at most $j+k$, so the product estimate gives
\eqref{eq:psi-high} without any increase in $b$ in the induction.

In $\psi_y(\tau\mathfrak b)$ each spatial derivative of the outer
function comes with a factor $\tau$. Thus \eqref{eq:psi-high}
makes the contribution of $\psi-\psi^0$ vanish even after any
fixed number of derivatives. The reference contribution has the
claimed limit by smoothness in $c$. In a composition with $i$
explicit $s$ derivatives and $l$ inner factors of positive orders
$j_r$ we use $(i+l)+\sum_r(j_r-1)=j$ when $i+\sum_rj_r=j$.
This absorbs one derivative into the fixed low index for the inner
function. The same arguments apply to one profile derivative.

\subsection{The regular part of the boundary operators}
Differentiating a H\"older datum composed with \eqref{eq:coordinate}
would cost a derivative of the datum. To estimate $E_i$ in
\eqref{eq:kernels}, we instead pull back the entire Dirichlet problem
so that the datum is fixed.

\begin{lemma}\label{lem:regular}
Fix $\beta=1/6$ and $\omega_1\in C_c^\infty((-L_R,L_R))$ equal to
one on the union of the supports in $Q$ of $\chi_R(s+Q^3/3)$ for
$s\in I^+$. For $w\in C^\beta([-L_R,L_R])$ set
$\mathcal E_{i,s}w=E_i[(\omega_1 w)(q(\cdot)/\tau)]$, extending
the datum by zero outside the patch. Then
\[
 \|\pr_s^j\mathcal E_{i,s}\|_{(C^\beta)^*}
           \le C_j\tau^{-\beta}(1+|u|_{j+b}).
\]
The linear estimate holds after one profile differentiation.
\end{lemma}

\begin{proof}
On the smaller of two concentric boundary arcs about zero set
$\Phi_s(t)=t_s(q_*(t))$. Cut off the displacement on the larger arc.
In the round disk extend this change of angle independently of
the radius near the circle, then cut off the displacement to zero
inside a collar.

\smallskip
\noindent\emph{The coefficients.}
Applying the fixed-arc estimate for $t_s-t_*$ with $0\le k\le2$
and composing with the fixed charts gives
\[
 \|\pr_s^j(\Phi_s-\id)\|_{k,\beta}
 \le C_{j,k}\tau^{3-k}(1+|u|_{j+k+b}),
 \qquad 0\le k\le2 ,
\]
also in the linear sense after one profile differentiation.
Here $\beta<\alpha$. For small $\tau$ the angular changes are
$C^1$-close to the identity on each circle. Hence $\Phi_s$ is a
diffeomorphism of $\overline D$ fixing the branch point. At fixed
$\tau$ the maps depend smoothly on the parameters by
Lemma~\ref{lem:uniformest}.

Write $\widehat a=a\circ\Phi_s$, $m_s=\det D\Phi_s$, and
$J_s^\# a=(J(a\circ\Phi_s^{-1}))\circ\Phi_s$. With
$B_s=(D\Phi_s)^{-1}$ we have
\[
 \widehat{D\Phi_s^{-1}}=B_s,\qquad
 \widehat{D^2\Phi_s^{-1}}=-B_sD^2\Phi_s[B_s\,\cdot,B_s\,\cdot].
\]
In these formulas $D^l$ denotes the $l$th spatial differential.
For the potential, a typical term in $\pr_s^j\widehat V_X$
is the contraction of
\[
 (D^l\pr_s^i V_X)\circ\Phi_s
       \quad\text{with}\quad
 \pr_s^{j_1}\Phi_s,\ldots,\pr_s^{j_l}\Phi_s,
 \qquad j_r\ge1,\quad i+\sum_r j_r=j .
\]
The potential estimate used in \eqref{eq:psi-high} costs at most $\tau^{-l}$
for the outer factor. The inner factors supply $\tau^{3l}$ in
$C^\beta$. Interpolation uses $(i+l)+\sum_r(j_r-1)=j$ after
one fixed increase of the low index. Thus the coefficients of
$J_s^\#$ and $m_s$ are tame in $C^\beta$ and converge uniformly
in that norm to the reference coefficients and $1$.

\smallskip
\noindent\emph{Harmonic extension.}
For a boundary datum $g$ put
$\mathcal P_s g=(H_D(g\circ\Phi_s^{-1}))\circ\Phi_s$. In round
coordinates near the boundary its kernel is
\[
 K_s(r,\theta,v)=P_r(\Theta_s(\theta)-\Theta_s(v))\Theta_s'(v),
 \qquad
 P_r(x)=\frac{1-r^2}{2\pi(1-2r\cos x+r^2)},
\]
where $\Theta_s$ denotes the changed angle. Write
$\delta=1-r$ and let $d$ be the circular distance from $\theta$
to $v$. The changed distance is comparable to $d$. Differentiating
the displayed formula, for $|x|\le\pi$ and $r\ge 1/2$ we have
\[
 |\pr_x^l P_r(x)|\le C_l\delta(\delta+|x|)^{-2-l},\qquad
 |\pr_r\pr_x^l P_r(x)|\le C_l(\delta+|x|)^{-2-l}.
\]
Each positive-order parameter derivative of
$\Theta_s(\theta)-\Theta_s(v)$ contributes a factor $d$, by the
$C^1$ estimates and periodicity of the angular displacement.
An angular derivative removes at most one such factor. Thus
\[
 |\pr_s^jK_s|\le T_j(u)\frac{\delta}{(\delta+d)^2},\qquad
 |\nabla_{r,\theta}\pr_s^j K_s|\le \frac{T_j(u)}{(\delta+d)^2}.
\]
In the rest of the disk the kernel is smooth with tame bounds.

Denote by $\mathcal P_s^{[j]}$ the operator with the differentiated
kernel. The kernel has integral $\varepsilon_j$, where
$\varepsilon_0=1$ and $\varepsilon_j=0$ for $j>0$. Since the
spatial gradient of this kernel has integral zero, we may subtract
$g(\theta)$ from the datum after differentiating the kernel.
Integration against $d^\beta$ gives
\[
 \big|\mathcal P_s^{[j]}g-\varepsilon_jg(\theta)\big|
       +\delta\,|\nabla\mathcal P_s^{[j]}g|
       \le T_j(u)\|g\|_{0,\beta}\delta^\beta .
\]
The boundary trace is therefore $\varepsilon_jg$. For two nearby
points at distance $h$ less than half their smaller boundary
distance, integrate the gradient on the segment. Otherwise both
boundary distances are at most $3h$ and comparison with the
boundary traces suffices. Thus
$\|\mathcal P_s^{[j]}\|_{C^\beta\to C^\beta}\le T_j(u)$.
These are actual operator-norm derivatives on the full H\"older
space. No density of smooth functions in $C^\beta$ is needed.
Indeed, applying Taylor's formula pointwise and to differences
at two points gives, for $s,s+h\in I^+$,
\[
 \|\mathcal P_{s+h}^{[j]}-\mathcal P_s^{[j]}
                -h\mathcal P_s^{[j+1]}\|
 \le \tfrac12 h^2\sup_{0\le t\le1}
                    \|\mathcal P_{s+th}^{[j+2]}\|.
\]
The same argument applies along $u+\epsilon v$ for fixed $\tau$
and smooth $u,v$. Only the first profile derivative is needed
in the uniform bounds.

\smallskip
\noindent\emph{The correction.}
For small $\tau$ the support of the datum is contained in the
smaller arc. There $q(s,\Phi_s(t))=q_*(t)$, so the pulled-back
datum is
\[
 g(t)=(\omega_1w)(q_*(t)/\tau),\qquad
 \|g\|_{0,\beta}\le C\tau^{-\beta}\|w\|_{0,\beta},
\]
with zero extension. It is independent of $s$ and of the profile
$u$. This scaling is the only loss in $\tau$.
The normalized eigenpair solves
$J_s^\#\widehat\psi=\mu\widehat\psi$,
$\int_D\widehat\psi^2m_s=1$. The implicit function theorem as
in Lemma~\ref{lem:green} gives tame bounds in
$C^{2,\beta}\times\R$. For the correction in \eqref{eq:kernels}
we solve
\[
 \begin{aligned}
 \mathcal D_s(W,\lambda)
    &:=\left(J_s^\#W+\lambda\widehat\psi,\int_D W\widehat\psi m_s\right)\\
    &=\left(\widehat V_X\mathcal P_s g,
               -\int_D(\mathcal P_sg)\widehat\psi m_s\right).
 \end{aligned}
\]
Here $W$ has zero trace. From this subspace of
$C^{2,\beta}$ times $\R$ to $C^\beta\times\R$, $\mathcal D_s$
is a small perturbation in operator norm of the invertible
reference operator, hence has uniformly bounded inverse. For $j\ge1$,
\[
 \pr_s^j\mathcal D_s^{-1}=-\mathcal D_s^{-1}
      \sum_{l=1}^j\binom jl
       (\pr_s^l\mathcal D_s)(\pr_s^{j-l}\mathcal D_s^{-1}).
\]
The total order in each product is $j$, so induction and interpolation
give the bounds \eqref{eq:tame} for the inverse. In particular
$\|\pr_s^jW\|_{2,\beta}\le T_j(u)\|g\|_{0,\beta}$.
The physical correction is $W\circ\Phi_s^{-1}$. Since
$\Phi_s^{-1}(0)=0$, its second differential at zero is
\[
 \begin{split}
 D^2(W\circ\Phi_s^{-1})(0)
 &=D^2W(0)[B_s(0)\,\cdot,B_s(0)\,\cdot]\\
 &\quad+DW(0)D^2\Phi_s^{-1}(0).
 \end{split}
\]
Thus parameter derivatives of this expression require at most two
spatial derivatives of $W$. The smooth kernel term in $E_i$ becomes
\[
 \int k_i(\Phi_s(t))\,\Phi_s'(t)\,g(t)\dd t
\]
in the straight boundary coordinate. In both terms all parameter
derivatives fall on the operators or their coefficients. Combining
the estimates with the bound for $g$ proves the lemma, including
its linear version.
\end{proof}

\subsection{Variation of the curve}
Let $w(s,Q)=D_0(s,Q)\chi_R(s+\xi)v(s+\xi)$ and
$\ell_\psi=\psi_{ty}(0)/\psi_y(0)$. Then
$N\cdot B[v]=\tau^{p_1+1}w$ in the new coordinate. Using
$t=\tau\mathfrak b(s,Q)$ in \eqref{eq:aug}, \eqref{eq:rs} and
\eqref{eq:kernels} gives
\begin{equation}\label{eq:local}
 \begin{split}
 K_Lv&=\int_{-L_R}^{L_R}\Psi\,\mathfrak b_Q\,w\dd Q,\\
 Uv&=\frac1\pi\fp\int_{-L_R}^{L_R}
        \frac{\mathfrak b_Q}{(\mathfrak b/Q)^2}\,w\,\frac{\dd Q}{Q^2}
      +\tau\mathcal E_{1,s}w-\tau^{-p_1}N_y(0)\cdot B[v](0),\\
 K_Sv&=\frac2\pi\fp\int_{-L_R}^{L_R}
        \frac{\mathfrak b_Q}{(\mathfrak b/Q)^3}\,w\,\frac{\dd Q}{Q^3}
      +\tau^2\mathcal E_{2,s}w\\
 &\hspace{12mm}-\tau^{1-p_1}N_{ty}(0)\cdot B[v](0)
                     -\tau\ell_\psi Uv .
 \end{split}
\end{equation}
In changing variables in the finite parts one may first insert
$|t|^\lambda$ for $\re\lambda>2$. Taylor subtraction continues
$|t|^\lambda/t^m$ to $\lambda=0$ for $m=1,2,3$. The Taylor
term of degree $m-1$ gives the odd function $1/t$, so the residue
at zero vanishes. Continuing the distributional identity
\[
 \pr_t(|t|^\lambda/t^r)=(\lambda-r)|t|^\lambda/t^{r+1},
 \qquad r=1,2,
\]
from the region of absolute convergence recovers precisely the
finite parts in \eqref{eq:kernels}, starting with $\pv\,t^{-1}$.
The same absence of a residue in $Q$ allows us to set
$\tau^\lambda(\mathfrak b/Q)^\lambda=1$ at $\lambda=0$.
This gives \eqref{eq:local} with no additional terms supported at
zero. For instance the power in the principal term of $K_S$ is
$\tau^{1-p_1}\tau^{p_1+1}\tau/\tau^3=1$.
Taylor subtraction through degree $m-1$ bounds a finite part on
the fixed patch by the $C^m$ norm of its numerator. Hence at most
three $Q$ derivatives are needed. At fixed $Q$, each $s$ derivative
of $v(s+\xi)$ acts directly on $v$. The loss $\tau^{-\beta}$ from
$\mathcal E_{i,s}$ is offset by $\tau$ in $U$ and $\tau^2$ in $K_S$.
At zero, $\tau^{-p_1}B[v](0)=(0,v_2(s),\tau v_1(s))$ since
$|s|\le3<R$.
Thus Lemma~\ref{lem:regular}, \eqref{eq:limits} and the product
rule give the linear tame bounds for $K,U$ and the bilinear bounds
after one profile derivative.

At fixed $c$, write $Z=DX(u)v$ and
$B_{\rm tot}=B[v]+\sum_i P_i Da_i[v]$. The difference
$Z|_{\pr D}-B_{\rm tot}=G'(h)Dh[v]$ is tangent and vanishes
through order two at zero because $h(0),h_t(0),h_{tt}(0)$ are
fixed. Differentiating \eqref{eq:chart} shows that $Z$ is harmonic
and infinitesimally conformal with vanishing first and second
derivatives at zero. Eliminating $m$ in \eqref{eq:compat} gives
\[
 LB_{\rm tot}+\frac{\mu}{\psi_y(0)}\,rB_{\rm tot}=0,\qquad
 SB_{\rm tot}=0.
\]
Let $\mathbf e=(1,0)^{\mathsf T}$ and set
\[
    \widetilde M=M+\frac{\mu}{\psi_y(0)}
                \mathbf e\,\big(rP_1,\tau^{-3}rP_2\big).
\]
Substituting $Da_1=\tau^{p_1+2}D\F_1$ and
$Da_2=\tau^{p_1-1}D\F_2$ and multiplying the two equations by
$\tau^{-p_1-2}$ and $\tau^{1-p_1}$, respectively, gives
\begin{equation}\label{eq:exact}
 \widetilde M D\F(u)v+Kv
          =-\frac{\mu\tau^{-2}}{\psi_y(0)}\,\mathbf e\,Uv .
\end{equation}

\begin{proposition}\label{prop:profilebounds}
For each fixed $R>4$ there exist an integer $b\ge11$ and $\tau_0>0$
such that for $0<\tau\le\tau_0$ and smooth profiles $u,v,w$ on $\T$
with $|u|_b\le1$, the estimates
\[
 |\F(u)|_j\le T_j(u),\qquad |D\F(u)v|_j\le T_j(u;v),\qquad
 |D^2\F(u)[v,w]|_j\le T_j(u;v,w)
\]
hold on $I$ for every $j\ge0$, with $T_j$ as in \eqref{eq:tame}.
\end{proposition}

\begin{proof}
By Lemma~\ref{lem:green}, the diagonal entries of $\widetilde M$
tend to one, the lower left entry tends to zero and the upper right
entry stays bounded. Thus $\widetilde M^{-1}$ is uniformly tame,
also after one profile derivative. Since $\tau^{-2}\mu=\tau(\mu/\tau^3)$,
solving \eqref{eq:exact} for $D\F(u)v$ gives the linear bound
by the estimates for $K,U$ above.

For fixed $\tau$ the implicit function argument in
Lemma~\ref{lem:uniformest} gives smooth dependence on $\epsilon,\delta$
for $u+\epsilon v+\delta w$ near $(0,0)$. Differentiating \eqref{eq:exact} in the
direction $w$ uses only one profile derivative of $K,U$ and the
coefficients, so the product estimate gives the bilinear bound.
Integration of $D\F(tu)u$ for $0\le t\le1$ gives the first bound
since $|\F(0)|_j=O_j(\tau^{1/4})$ by \eqref{eq:parity} and
\eqref{eq:target}. The loss $b$ is fixed because \eqref{eq:high}
and \eqref{eq:psi-high} count spatial and parameter derivatives
together, and Taylor subtraction in \eqref{eq:local} costs at most
three extra $Q$ derivatives.
\end{proof}

\section{A right inverse on an interval}\label{sec:inverse}

We solve $Kv=w$ on $I$ by extending the equation to the circle
$\T$. Away from $I$ we can adjust the mean of the right-hand
side and replace the operator by a translation-invariant model.

\begin{proposition}\label{prop:inverse}
For a fixed integer $b$ sufficiently large, one can choose $R$
and then $\tau_0>0$ so that for $0<\tau\le\tau_0$ and smooth
$u$ with $|u|_b\le1$ there is a linear map
$\mathcal B(u):C^\infty(I,\R^2)\to C^\infty(\T,\R^2)$ with
\[
 K\mathcal B(u)w=w\ \text{on } I,\qquad
 |\mathcal B(u)w|_j\le C_j\big(|w|_{j+b}+(1+|u|_{j+b})|w|_b\big).
\]
The same construction gives a bounded right inverse for data in the
full H\"older space $C^{7/6}(I)\times C^{1/6}(I)$. Its output
$v=\mathcal B(u)w$ satisfies
\[
 v_1+\lambda v_2\in C^{5/6}(\T),\qquad v_2\in C^{1/2}(\T),
\]
with the uniform estimate \eqref{eq:adapted-norm}. The smooth
coefficient $\lambda$ is defined in Section~\ref{subsec:cancellation}.
\end{proposition}

\subsection{The limiting operator}
For a continuous periodic function $v$ of mean zero let
\[
                 A_jv(s)=\int_\R Q^jv(s+Q^3/3)\dd Q,\qquad j=0,1 .
\]
The integrals at infinity converge by integration by parts with the
bounded periodic primitive of $v$ after putting $\xi=Q^3/3$. Let
$\sigma_*=\psi_{*,y}(0)$. Dropping the cutoff and taking the limits
\eqref{eq:limits} in the two principal terms of \eqref{eq:local}
gives the operator
\begin{equation}\label{eq:model}
 \K_0 z=
 \begin{pmatrix}
  \sigma_*(A_0z_1+2aA_1z_2)\\[2pt]
  (2/\pi)\pr_s(\tfrac12 A_0z_1+2aA_1z_2)
 \end{pmatrix}.
\end{equation}
Indeed $(\fp\,Q^{-2})'=-2\fp\,Q^{-3}$ and
$(\pv\,Q^{-1})'=-\fp\,Q^{-2}$, whereas
$\pr_Qv(s+Q^3/3)=Q^2 v'(s+Q^3/3)$. Integration by parts gives the
factors $1/2$ and $1$, respectively.

Let $\beta=1/6$ as before, and set
\[
 E=C^{5/6}(\T)\times C^{1/2}(\T),\qquad
 G_0=C^{1+\beta}(\T)\times C^\beta(\T).
\]
We use the sum norm on products. A dot denotes the subspace of
functions with mean zero in each component. We claim that
$\K_0:\dot E\to\dot G_0$ is an isomorphism.
In the variable $\xi$ the kernels of $A_0,A_1$ are
$3^{-2/3}|\xi|^{-2/3}$ and
$3^{-1/3}\sgn(\xi)|\xi|^{-1/3}$. On $e^{i\omega s}$, where
$\omega=\pi n/4$ and $0\ne n\in\mathbb Z$, their multipliers are
\begin{equation}\label{eq:multipliers}
 \begin{split}
 m_0(\omega)&=2\cdot3^{-2/3}\Gamma(1/3)\cos(\pi/6)|\omega|^{-1/3},\\
 m_1(\omega)&=2i\cdot3^{-1/3}\Gamma(2/3)\sin(\pi/3)
                       \sgn(\omega)|\omega|^{-2/3}.
 \end{split}
\end{equation}
Here $\Gamma(r)=\int_0^\infty e^{-x}x^{r-1}\dd x$ is Euler's gamma
function. The formulas follow by inserting $e^{-\epsilon|\xi|}$,
integrating on each half-line and letting $\epsilon$ decrease to zero.
In particular the determinant of the matrix symbol in
\eqref{eq:model} is
\[
 \frac{2a\sigma_*}{\pi}\,i\omega\,m_0(\omega)m_1(\omega).
\]
Its absolute value is a positive constant on the nonzero modes.
For $w\in\dot G_0$ put
$g_0=w_1/\sigma_*$ and $g_1=(\pi/2)\pr_s^{-1}w_2$, where the
primitive has mean zero. Equation \eqref{eq:model} is equivalent to
\begin{equation}\label{eq:solvemodel}
        A_0 z_1=2(g_0-g_1),\qquad 2a A_1 z_2=2g_1-g_0 .
\end{equation}
Both right sides are in $C^{7/6}$. Thus the two exponents on the
input side are $7/6-1/3=5/6$ and $7/6-2/3=1/2$.

Here is the multiplier estimate justifying the isomorphism on
the full H\"older spaces (cf.~\cite[Ch.~2]{BCD}). Use a smooth
dyadic partition with low band $\Delta_{-1}$ and annular bands
$\Delta_l$ at $|\omega|\asymp 2^l$, $l\ge0$. For nonintegral $r>0$,
\[
 \|f\|_{C^r}\asymp\|\Delta_{-1}f\|_\infty+
                      \sup_{l\ge0}2^{lr}\|\Delta_l f\|_\infty .
\]
Indeed the annular kernels on the line have all moments zero, so
one can subtract the Taylor polynomial of degree $k=\lfloor r\rfloor$
before periodizing. Conversely each derivative on a band costs
$O(2^l)$ by inserting a slightly larger cutoff. For the difference
of the $k$th derivatives at distance $h$, sum the resulting bounds
$C2^{-l(r-k)}\min(1,2^l h)$ to obtain $O(h^{r-k})$.
A smooth symbol homogeneous of degree $p$ off zero has, after
localization to a band, a kernel of $L^1$ norm $O(2^{lp})$ by
dilation and periodization. Applying this estimate to
\eqref{eq:multipliers} and their reciprocals gives the required
bounds in both directions of \eqref{eq:solvemodel}. The identities
hold coefficientwise in Fourier series, so no density in the
H\"older norm is needed.

\subsection{Cancellation at the branch}\label{subsec:cancellation}
The coefficient of $v_2$ in the first integral of \eqref{eq:local}
may have a small nonzero value at $Q=0$. Such a term would gain only
$1/3$ derivative on an input of order $1/2$, giving $5/6$ where
$7/6$ is required. Smallness of this coefficient cannot supply
the missing regularity. To cancel it, take a smooth cutoff
$\omega_0$ equal to one on $I$ and supported in $(-2,2)$, and a
second cutoff $\omega_2\in C_c^\infty((-3,3))$ equal to one on
a neighborhood of $\supp\omega_0$. Define
\[
 \lambda(s)=\omega_2(s)\frac{(D_0)_2(s,0)}{(D_0)_1(s,0)}
 \qquad (s\in I^+)
\]
and extend by zero to the rest of $\T$. By \eqref{eq:limits} the
denominator stays away from zero and $\lambda\to0$ in $C^6$ on
the low norm ball, increasing $b$ if necessary.
For $z\in\dot E$ set
\begin{equation}\label{eq:triangular}
         v=\mathcal T z,\qquad
         v_1(x)=z_1(x)-\lambda(x)z_2(x),\qquad v_2(x)=z_2(x).
\end{equation}
In both principal integrals of \eqref{eq:local}, the coefficient
of $z_2(s+\xi)$ contains the factor
\[
 C(s,Q)=(D_0)_2(s,Q)-(D_0)_1(s,Q)\lambda(s+Q^3/3).
\]
It vanishes at $Q=0$ near $\supp\omega_0$. Thus for every $i\ge0$,
at fixed $Q$,
\[
 \pr_s^i C(s,Q)=Q\int_0^1(\pr_s^i\pr_Q C)(s,rQ)\dd r .
\]
Thus the factor $Q$ persists under $s$ differentiation. For
$z_2\in C^{1/2}$ the difference $z_2(s+\xi)-z_2(s)$ is
$O(|Q|^{3/2})$. In the $Q^{-3}$ integral this extra factor improves
the bound on the difference term from $O(|Q|^{-3/2})$ to the
integrable $O(|Q|^{-1/2})$.

Write $\mean w=\tfrac18\int_{-4}^4w(s)\dd s$. Fix a smooth
periodic $\rho_0$ of mean one supported outside $I$ and put
\[
 Pw=w-\rho_0\mean w,\qquad H=\omega_0(K\mathcal T-\K_0),\qquad
 \K=P(\K_0+H).
\]
Thus $P$ projects onto functions of mean zero without changing
their values on $I$. Only values of $K$ on $I^+$ enter the
definition, and $\K z=K\mathcal T z$ on $I$ for smooth
$z\in\dot E$. For general $z\in\dot E$, the first component of
$\mathcal Tz$ may have only $C^{1/2}$ regularity. Accordingly
we keep $C(s,Q)z_2(s+\xi)$ together in the integrals defining
the localized operator.

\subsection{Comparison in the low norms}
\begin{lemma}\label{lem:lowcomparison}
For $R$ sufficiently large and then $\tau$ sufficiently small,
uniformly on the low norm ball of Proposition~\ref{prop:inverse},
\begin{equation}\label{eq:small}
 \|\K-\K_0\|_{\dot E\to\dot G_0}
                <(2\|\K_0^{-1}\|_{\dot G_0\to\dot E})^{-1}
\end{equation}
holds.
\end{lemma}

\begin{proof}
Let $\K_{0,R}$ be obtained from the model on $I^+$ by inserting
$\chi_R(s+\xi)$ in the integrands \emph{before} integration by
parts. Thus its two rows use the kernels $\dd Q$ and
$(2/\pi)\fp\,\dd Q/Q^3$ with the model coefficients in
\eqref{eq:limits}. We estimate the two differences in
\[
 H=\omega_0(\K_{0,R}-\K_0)+\omega_0(K\mathcal T-\K_{0,R}).
\]

\smallskip
\noindent\emph{Model tails.}
Set $x=s+\xi$ and write $k_\nu(r)$ for either $|r|^{-\nu}$ or
$\sgn(r)|r|^{-\nu}$, with $\nu=1/3,2/3$. For $|s|\le2$ and $R>4$
we have $|x-s|\ge |x|/2$ on the support of $1-\chi_R(x)$. Hence
\[
 \big\|\pr_x\pr_s^j\big[(1-\chi_R(x))k_\nu(x-s)\big]\big\|_{L^1_x}
     \le C_j R^{-\nu-j}.
\]
Indeed the derivative on the kernel gives an integrable power
$|x|^{-\nu-j-1}$, while $\chi_R'$ is $O(R^{-1})$ on a set of
length $O(R)$. In the first row integrate by parts against the
bounded periodic primitive of each mean-zero input. This gives
$C_j R^{-1/3}\|z\|_E$ for every fixed derivative of the tail.
In the second row the two kernels already decay as $|\xi|^{-5/3}$
and $|\xi|^{-4/3}$, respectively, giving the same bound by direct
integration. All these constants are independent of $R$.

\smallskip
\noindent\emph{Coefficients on the fixed patch.}
Fix $R$ and let $\eta_R(\tau)$ be the supremum over $|u|_b\le1$
of the sum of the $C^6$ norms of the differences in
\eqref{eq:limits} and $\|\lambda\|_{C^6(\T)}$. For $b$ large enough
this tends to zero. In the first row of $K\mathcal T-\K_{0,R}$
and the principal term of its second row, the differences of
the numerators, column by column, are $O_R(\eta_R(\tau))$ in
$C^5$ after removing the translated inputs. This follows from
\eqref{eq:local} since the numerators use at most one derivative
of $\mathfrak b$ and $\mathfrak b/Q$ stays away from zero.

We work near $\supp\omega_0$ and initially take smooth inputs.
In the first row write each coefficient of $z_i(s+\xi)$ as
\[
  \theta(Q)\big(a_0(s)+Q a_1(s)\big)+Q^2 a_2(s,Q),
\]
where $\theta$ is a fixed smooth cutoff equal to one near zero.
In column two
$a_0=0$ by \eqref{eq:triangular}. The polynomial terms give $A_0,A_1$
up to smooth tails. The remainder has kernel
$a_2(s,(3\xi)^{1/3})$ in $\xi$ after substitution. It is
continuous across zero with weak $\xi$ derivative bounded there by
$C_R\eta_R(\tau)|\xi|^{-2/3}$. Differentiating the output and
integrating by parts replaces this kernel by its
$(\pr_s-\pr_\xi)$ derivative. The resulting kernel and its
$s$ derivative have $L^1_\xi$ norms $O_R(\eta_R(\tau))$.
Thus the output derivative is $C^{1/2}$, by taking differences
in the coefficient and in $z_i(s+\xi)$ separately.

In the principal term of the second row let $a_{ij}(s)$ be the
coefficient of $Q^j$ in column $i$ of the numerator, including
the factor $2/\pi$. Expand through degree two before division
by $Q^3$, using the same cutoff. By the cancellation in
Section~\ref{subsec:cancellation}, $a_{20}=0$. Thus degrees zero
and one give, up to smooth tails,
\[
 \tfrac12 a_{10}\pr_s A_0 z_1+
       \sum_{i=1}^2 a_{i1}\pr_s A_1 z_i .
\]
These operators lose $2/3$ and $1/3$ derivative, respectively.
Thus even the least regular contributions have exponent
$5/6-2/3=1/2-1/3=\beta$. Degree two gives
$\pv\,\dd Q/Q=\pv\,\dd\xi/(3\xi)$. After localization and
periodization its kernel differs from
$(\pi/24)\pv\cot(\pi\xi/8)$ by a smooth function. The cotangent
kernel has multiplier proportional to $\sgn(\omega)$, so the same
dyadic estimate applies. The remainder after degree two is
integrable in $Q$, also after differentiation in $s$ at fixed $Q$.

In the contribution $-\tau\ell_\psi U$ in \eqref{eq:local}, the
constant Taylor term of the numerator uses, up to a smooth tail,
\[
  \fp\int_{\R} z_i(s+Q^3/3)\,\frac{\dd Q}{Q^2}
          =\pr_s A_1 z_i(s).
\]
This is the same integration by parts as in \eqref{eq:model}.
It costs $1/3$ derivative, leaving at least $1/2-1/3=\beta$.
The linear term gives a localized Hilbert transform and the
remainder is integrable. Both point evaluations in $K_S$ are
$O_R(\tau)\|z\|_E$ in $C^\beta$ since
$\tau^{-p_1}B[v](0)=(0,v_2(s),\tau v_1(s))$
and $N_y(0),N_{ty}(0),\ell_\psi$ are uniformly bounded in $C^1$.
All these estimates use at most three $Q$ derivatives and two
additional $s$ derivatives of the coefficients.

\smallskip
\noindent\emph{Regular functionals.}
The function $z_i(s+Q^3/3)$ is bounded in
$C^\beta_s(C^\beta_Q)$ on the patch
by $C_{L_R}\|z\|_E$. Indeed the mixed difference with steps $h,k$ is
bounded by
\[
 C_{L_R}\|z\|_E\min\{|h|^{1/2},|k|^{1/2}\}
                   \le C'_{L_R}\|z\|_E |h|^\beta |k|^\beta
 \qquad (|h|,|k|\le 1).
\]
Multiplication by smooth coefficients preserves this estimate.
For a function $w_s$ with these mixed bounds, write
\[
 \mathcal E_{i,s+h}w_{s+h}-\mathcal E_{i,s}w_s
 =\mathcal E_{i,s+h}(w_{s+h}-w_s)
  +(\mathcal E_{i,s+h}-\mathcal E_{i,s})w_s .
\]
Lemma~\ref{lem:regular} for zero and one parameter derivative
bounds the two terms by $C_R\tau^{-\beta}(|h|^\beta+|h|)\|z\|_E$
for the inputs in \eqref{eq:local}. Both regular terms in the
second row have the prefactor $\tau^2$, since the one in $U$ is
multiplied by $-\tau\ell_\psi$. Their total $C^\beta$ norm is
therefore at most $C_R\tau^{2-\beta}\|z\|_E$.
There is no such remainder in the first row.

\smallskip
\noindent\emph{Passage to the full spaces.}
For $0\le\varepsilon<1/6$ write
\[
 E_\varepsilon=C^{5/6-\varepsilon}\times C^{1/2-\varepsilon},
 \qquad G_\varepsilon=C^{7/6-\varepsilon}\times C^{1/6-\varepsilon}.
\]
Thus $E_0=E$. In the finite part with $Q^{-3}$, subtract $z_i(s)$
from $z_i(s+\xi)$, retaining a finite part only for the smooth
coefficient multiplying $z_i(s)$. For the two differences the
powers of $|Q|$ at zero are
\[
 3(5/6-\varepsilon)-3
     =1+3(1/2-\varepsilon)-3=-1/2-3\varepsilon>-1.
\]
The same subtraction suffices for $Q^{-2}$. The preceding bounds
on smooth inputs apply from $\dot E_\varepsilon$ to
$\dot G_\varepsilon$ as well. The mixed difference estimate for
the regular terms still holds with the original $\beta$ in both
variables since $1/2-\varepsilon>2\beta$.

Smooth functions need not be dense in the full H\"older norm.
Convolve $z\in\dot E$ with a nonnegative periodic approximate identity
of mass one. The resulting functions have norms at most $\|z\|_E$
and converge to $z$ in $E_\varepsilon$ for $0<\varepsilon<1/6$.
The defining integrals converge pointwise by the preceding subtraction
and the mixed difference estimate. The bounds on smooth inputs at the
smaller exponents give convergence in $G_\varepsilon$, including
uniform convergence of the first derivative in the first row.
Passing to the limit in each difference quotient before taking its
supremum now gives the original $G_0$ estimate. This argument applies
also to each commutator used below.

Combining the estimates for the two rows of $H$ gives
\begin{align*}
 \|H_1z\|_{1,\beta}&\le
 [CR^{-1/3}+C_R\eta_R(\tau)]\|z\|_E,\\
 \|H_2z\|_{0,\beta}&\le
 [CR^{-1/3}+C_R(\eta_R(\tau)+\tau+\tau^{2-\beta})]\|z\|_E .
\end{align*}
Since $P$ is bounded and $P\K_0=\K_0$, we obtain
\[
 \|\K-\K_0\|_{\dot E\to\dot G_0}
  \le C R^{-1/3}
       +C_R\big(\eta_R(\tau)+\tau+\tau^{2-\beta}\big).
\]
Choose $R$ so that the first term is less than
$1/(4\|\K_0^{-1}\|)$ and then choose $\tau$ small enough that the
second is less than the same number. This proves \eqref{eq:small}.
\end{proof}

\subsection{Higher derivatives and restriction to the interval}
By \eqref{eq:small}, a Neumann series gives
$\|\K^{-1}\|_{\dot G_0\to\dot E}\le 2\|\K_0^{-1}\|$. To control
higher derivatives let $\mathcal C_0=\K$ and
$\mathcal C_{i+1}=[\pr_s,\mathcal C_i]$ on smooth mean-zero inputs.
Since $\K_0$ commutes with translations and
$[\pr_s,P]=-\rho_0'\mean{\cdot}$,
\[
 \mathcal C_1z=-\rho_0'\mean{Hz}+P[\pr_s,H]z .
\]
For a localized integral $T_a z=\fp\int a(s,Q)z(s+Q^3/3)\dd Q/Q^m$
we have $[\pr_s,T_a]=T_{\pr_s a}$, since the derivative of the
translated input cancels. At fixed $Q$ this preserves the factor
$Q$ in the second column.

To check the derivative count, write a regular term of the second row as
$Tz=\tau^2\mathcal E_{k,s}(a(s,\cdot)z(s+\xi))$, including the
cutoffs in $a$. Its $i$th iterated commutator with $\pr_s$ is
\[
 \tau^2\sum_{l=0}^i\binom il
 (\pr_s^l\mathcal E_{k,s})\big((\pr_s^{i-l}a)z(s+\xi)\big).
\]
By Lemma~\ref{lem:regular} and the mixed difference estimate in
Lemma~\ref{lem:lowcomparison}, the $C^\beta$ norm of the $l$th
term is at most
\[
 C_{i,R}\tau^{2-\beta}(1+|u|_{l+b})(1+|u|_{i-l+b})\|z\|_E .
\]
Here $b$ includes one $Q$ derivative of $a$ and one extra $s$
derivative for differences of $a$ and the functional.
For $i>0$ the interpolation exponents
$l/i$ and $(i-l)/i$ sum to one. Thus the two factors involving
$u$ have product at most $C_i(1+|u|_{i+b})$. For $i=0$ use $|u|_b\le1$.

For the singular terms the same count applies to the coefficients,
with the fixed spatial and parameter orders of
Lemma~\ref{lem:lowcomparison} absorbed into $b$. Thus for one $b$
independent of $i$,
\begin{equation}\label{eq:commbound}
 \|\mathcal C_i\|_{\dot E\to\dot G_0}\le C_i(1+|u|_{i+b}).
\end{equation}

Write $T_h y(s)=y(s+h)$ and $L_i(h)=T_h\mathcal C_i T_{-h}$.
The operators $L_i(h)$ depend smoothly on $h$ in operator norm,
even though translations need not be strongly continuous on the
full H\"older spaces. Indeed, on smooth inputs $y$ we have
$\pr_h L_i(h)y=L_{i+1}(h)y$, so Taylor's formula gives
\[
 (L_i(h)-\mathcal C_i-h\mathcal C_{i+1})y
    =h^2\int_0^1(1-r)L_{i+2}(rh)y\dd r .
\]
Translation preserves both norms, so the $G_0$ norm of the left
side is at most $\tfrac12 h^2\|\mathcal C_{i+2}\|\|y\|_E$.
For arbitrary $y\in\dot E$, apply the estimate to its mollifications.
For each fixed $h$ the left sides converge in $G_\varepsilon$,
$0<\varepsilon<1/6$, by the smaller-exponent bounds for the
commutators. The $E$ norms of the mollifications are bounded by
$\|y\|_E$, so lower semicontinuity gives the same estimate for $y$.
Conjugating by $T_t$ now yields
\[
 \|L_i(t+h)-L_i(t)-hL_{i+1}(t)\|_{\dot E\to\dot G_0}
     \le \tfrac12 h^2\|\mathcal C_{i+2}\|_{\dot E\to\dot G_0}.
\]
It follows for every $i$ that $L_i'=L_{i+1}$ in operator norm.

Let $\K z=w$ for smooth $w\in\dot G_0$. Since inversion on the
open set of isomorphisms is smooth by the Neumann series,
\[
 T_h z=L_0(h)^{-1}T_h w
\]
depends smoothly on $h$ in $\dot E$. Evaluation at each point is
continuous on $E$, hence $z$ is smooth. Differentiating
$L_0(h)T_hz=T_hw$ at zero gives
\[
 \K\pr_s^j z=\pr_s^j w-
      \sum_{i=1}^j\binom ji\mathcal C_i\pr_s^{j-i}z .
\]
Only commutators through order $j$ occur in this identity.

Put $Z_j=\sum_{l=0}^j\|\pr_s^l z\|_E$,
$W_j=\sum_{l=0}^j\|\pr_s^l w\|_{G_0}$ and $U_j=1+|u|_{j+b}$.
Summing the estimates of the commuted equations through order $j$
gives
\[
 Z_j\le C_j\Big(W_j+\sum_{i=1}^j U_i Z_{j-i}\Big).
\]
Since $U_0\le2$, interpolation and Young's inequality give, for
$1\le i\le j$ and every $\delta>0$,
\[
 U_i Z_{j-i}\le C_j (U_j Z_0)^{i/j}Z_j^{1-i/j}
        \le \delta Z_j+C_{j,\delta}U_j Z_0.
\]
Choose $\delta$ so that $jC_j\delta<1/2$ and use the uniform bound
$Z_0\le C W_0$. Writing $Z_j=\|z\|_{E,j}$ and
$W_j=\|w\|_{G_0,j}$, we obtain
\begin{equation}\label{eq:tameinverse}
       \|z\|_{E,j}\le C_j\big(\|w\|_{G_0,j}
                           +(1+|u|_{j+b})\|w\|_{G_0}\big).
\end{equation}

Finally, we extend the data on $I$ using one operator for all
orders of regularity.

\begin{lemma}[{\cite[pp.~625--626]{Seeley}}]\label{lem:extension}
There is a single linear extension
$\mathcal A_I:C^\infty(I)\to C^\infty(\T)$ which is bounded in
every $C^j$ norm and in $C^{j+\nu}$ for $0<\nu<1$.
\end{lemma}

\begin{proof}
Move the right endpoint to zero. On $x>0$ use
$\sum_{l\ge0} a_l(\chi_0 f)(-2^l x)$ with $\chi_0$ supported in
the endpoint chart and equal to one near zero. Let $a_l$ be the
limit as $m\to\infty$ of the Lagrange coefficients
\[
               \prod_{\substack{0\le r\le m\\r\ne l}}
                              \frac{-1-2^r}{2^l-2^r}.
\]
For $r>l$ the factor is $(1+2^{-r})/(1-2^{l-r})$.
The sum of the absolute deviations from one is bounded uniformly
in $l$, so the product converges and is uniformly bounded. The factors $r<l$
give a product bounded by $C2^{-l(l+1)/2}$, by factoring out
$2^{r-l}$ and using convergence of the products of $1+2^{-r}$
and $(1-2^{-r})^{-1}$ for $r\ge1$. Hence
$\sum_l |a_l|2^{lj}<\infty$ for every $j$. Polynomial interpolation
followed by passage to the limit yields $\sum_l a_l(-2^l)^j=1$.
Thus all derivatives match at zero for smooth $f$.
The formula also applies directly to $C^{j+\nu}(I)$ for
$0\le\nu<1$. On the exterior side each term contributes at most
$C_{j,\nu}|a_l|2^{l(j+\nu)}\|f\|_{C^{j+\nu}}$ to the norm.
These bounds are summable. The moment identities give matching
derivatives through order $j$, so the H\"older estimate across
the endpoint follows by splitting differences there. Reflect at
the other endpoint and use patches small enough that the extension
vanishes near $\pm4$.
\end{proof}

\begin{proof}[Proof of Proposition~\ref{prop:inverse}]
Apply Lemma~\ref{lem:extension} componentwise and put
\[
                  \mathcal B(u)w=\mathcal T\K^{-1}P\mathcal A_Iw.
\]
Both $\mathcal A_I$ and $P$ leave the prescribed values on $I$
unchanged. For $w\in C^{7/6}(I)\times C^{1/6}(I)$ we obtain
$v=\mathcal B(u)w\in\mathcal T\dot E$, with
\begin{equation}\label{eq:adapted-norm}
 \|v_1+\lambda v_2\|_{C^{5/6}(\T)}+\|v_2\|_{C^{1/2}(\T)}
 \le C\big(\|w_1\|_{C^{7/6}(I)}+\|w_2\|_{C^{1/6}(I)}\big).
\end{equation}
The definition of $\K$ and the cancellation in \eqref{eq:triangular}
give $Kv=w$ on $I$ with the integrals interpreted as above.
For smooth $w$ write $z=\K^{-1}P\mathcal A_I w$. We have
$\|P\mathcal A_Iw\|_{G_0,j}\le C_j|w|_{j+2}$. Using
\eqref{eq:tameinverse}, then applying the product estimate to
\eqref{eq:triangular} with $\|\lambda\|_{C^j}\le C_j(1+|u|_{j+b})$,
we obtain
\begin{align*}
 \|z\|_{E,j}&\le C_j\big(|w|_{j+2}+(1+|u|_{j+b})|w|_2\big),\\
 |\mathcal T z|_j&\le C_j\big(\|z\|_{E,j}
                       +(1+|u|_{j+b})\|z\|_E\big).
\end{align*}
These give the asserted bound for integer orders with $b\ge2$
large enough to cover the coefficient estimates.
\end{proof}

\section{Solving the two equations}\label{sec:iteration}

Fix $R$ as in Proposition~\ref{prop:inverse}. For smooth data
$w:I\to\R^2$ put
\[
       \mathcal R_u w=-\mathcal B(u)(\widetilde M w),\qquad e=\F(u).
\]
Since $K\mathcal R_u w=-\widetilde M w$ on $I$, substitution in
\eqref{eq:exact} and elimination of $\mu$ by \eqref{eq:green} give
\begin{equation}\label{eq:error}
  D\F(u)\mathcal R_u w-w
    =-\tau^{p_1-3}\frac{M_{11}\F_1'+M_{12}\F_2'}
          {m_c\psi_y(0)}\,\widetilde M^{-1}\mathbf e\,U\mathcal R_u w .
\end{equation}
Here primes denote $s$ derivatives and $\mathbf e=(1,0)^{\mathsf T}$.
The defect is linear in $w$ and contains a derivative of the
current error $e$. We claim that for one fixed integer $b$,
\begin{equation}\label{eq:quadratic}
 \begin{split}
 |D\F(u)\mathcal R_u w-w|_j\le C_j\big(&|e|_{j+b}|w|_b+
                 |e|_b|w|_{j+b}\\
                &+(1+|u|_{j+b})|e|_b|w|_b\big).
 \end{split}
\end{equation}

Choose an integer $r\ge1$ giving a common loss in \eqref{eq:tame}
for $\F,D\F,D^2\F,U,\mathcal B$ and the coefficients in
\eqref{eq:error}, including $\widetilde M^{\pm1}$. This is possible
by Lemma~\ref{lem:green}, the estimates following \eqref{eq:local}
and Propositions~\ref{prop:profilebounds} and~\ref{prop:inverse},
since $m_c\psi_y(0)$ stays bounded away from zero.

For two linear operators $A(u),B(u)$ satisfying \eqref{eq:tame}
with losses $r_1,r_2$, respectively, set $l=r_1+r_2$. On
$|u|_l\le1$ we have $|B(u)w|_{r_1}\le C|w|_l$, whence
\[
 |A(u)B(u)w|_j\le C_j\big(|w|_{j+l}+(1+|u|_{j+l})|w|_l\big).
\]
Thus $\mathcal R_u$ and $U\mathcal R_u$ lose at most $2r$ and
$3r$ derivatives, respectively. Applying the product estimate
to \eqref{eq:error}, with $e'$ as a separate factor and
$\tau^{p_1-3}\le1$, proves \eqref{eq:quadratic}. We may take
$b=3r+1$ there and in \eqref{eq:tame} for $\F,D\F,D^2\F$ and
$\mathcal R_u$. All bounds hold on $|u|_b\le1$ for
$0<\tau\le\tau_*$ with a single $\tau_*>0$, since only the low
order estimates require smallness of $\tau$.

We give the smoothing iteration to keep the required size of
the initial error independent of $\tau$ (compare
\cite[Part~III, \S3.3, Theorem~3.3.1]{Hamilton}). We use no
profile derivative of $\mathcal R_u$.

\begin{proposition}\label{prop:iteration}
For every sufficiently small $\tau>0$ there exists
$u\in C^\infty(\T,\R^2)$ with $|u|_b\le1$ for which
$\F(u)=0$ on $I$.
\end{proposition}

\begin{proof}
Let $S_\theta$, $\theta\ge2$, denote convolution of the periodic
extension on $\R$ with $\theta\kappa_0(\theta x)$, where
$\kappa_0$ is a real even Schwartz function of integral one whose
Fourier transform is constant near zero and compactly supported.
All positive-order moments vanish. Differentiation and Taylor's
formula give, for integers $l\ge j\ge0$,
\begin{equation}\label{eq:smooth}
 |S_\theta v|_l\le C_l\theta^{l-j}|v|_j,\qquad
 |(1-S_\theta)v|_j\le C_l\theta^{j-l}|v|_l .
\end{equation}

Set $a_0=3b+3$ and $d_0=2b+2$. For $V=\mathcal R_u e$ and
$|u|_{a_0}\le1$, two applications of \eqref{eq:tame} give
\begin{equation}\label{eq:growth}
 |e|_k+|V|_k\le C_k(1+|u|_{k+d_0}),\qquad
 |V|_{a_0-b}\le C|e|_{a_0}.
\end{equation}
Here $|e|_b$ is bounded since $2b\le a_0$. Starting with $u_0=0$,
define
\[
 \theta_n=\theta_0^{(3/2)^n},\quad e_n=\F(u_n),\quad
 V_n=\mathcal R_{u_n}e_n,\quad h_n=S_{\theta_n}V_n,\quad
 u_{n+1}=u_n-h_n .
\]
We choose $\theta_0\ge2$ below.

\smallskip
\noindent\emph{Growth in high norms.}
As long as $|u_i|_{a_0}\le1$ through step $n$,
\eqref{eq:smooth} and \eqref{eq:growth} at order $k-d_0$ give
\[
 1+|u_{i+1}|_k\le(1+C_k\theta_i^{d_0})(1+|u_i|_k),
                   \qquad k\ge d_0,\quad i\le n .
\]
Since $\prod_{i<n}\theta_i\le\theta_n^2$ and
$\sup_{n\ge0}(1+C_k)^n2^{-2(3/2)^n}<\infty$, iteration gives
$1+|u_n|_k\le C'_k\theta_n^{B_0}$ with $B_0=2d_0+2$.
Lower orders are controlled by order $d_0$. Using this bound at
order $k+d_0$ in \eqref{eq:growth} yields
\begin{equation}\label{eq:highgrowth}
 1+|u_n|_k+|e_n|_k+|V_n|_k\le C''_k\theta_n^{B_0}
                          \qquad(k\ge0).
\end{equation}
The exponent is independent of $k$.

\smallskip
\noindent\emph{Decay of the error.}
Choose integers $A_*,l$ such that
\[
 A_*>2(B_0+4b),\qquad
 l\ge\max\{a_0+b(A_*+B_0),\ a_0+b+2B_0+2A_*\}.
\]
We prove by induction that
\[
           |u_n|_{a_0}\le1/2,\qquad |e_n|_{a_0}\le\theta_n^{-A_*}.
\]
Assume these bounds through step $n$. Smoothing from order $a_0-b$
in \eqref{eq:growth} gives
\begin{equation}\label{eq:step}
       |h_n|_{a_0+j}\le C_j\theta_n^{j+b-A_*},\qquad j\ge0 .
\end{equation}
For $0\le t\le1$, since $(3/2)^i\ge1+i/2$,
\[
 |u_n-th_n|_{a_0}\le\sum_{i=0}^n|h_i|_{a_0}
 \le\frac{C_h\theta_0^{b-A_*}}{1-\theta_0^{(b-A_*)/2}} .
\]
We require the last expression to be at most $1/2$. This proves
the first induction bound at $n+1$ and keeps the whole segment
in the domain of the estimates.

By the smooth dependence in Lemma~\ref{lem:uniformest}, Taylor's
formula along this segment gives
\begin{align*}
 e_{n+1}={}&e_n-D\F(u_n)V_n+D\F(u_n)(1-S_{\theta_n})V_n\\
            &+\int_0^1(1-t)D^2\F(u_n-th_n)[h_n,h_n]\dd t .
\end{align*}
For the first difference, interpolation and \eqref{eq:highgrowth}
give
\[
 |e_n|_{a_0+b}\le C\theta_n^{-A_*+b(A_*+B_0)/(l-a_0)}
                    \le C\theta_n^{1-A_*}.
\]
By \eqref{eq:quadratic} with $w=e_n$ the difference is bounded
in order $a_0$ by $C\theta_n^{B_0+1-2A_*}$. For the smoothing
error, \eqref{eq:tame} and \eqref{eq:smooth} give the bound
\[
 C(1+|u_n|_{a_0+b})\theta_n^{a_0+b-l}|V_n|_l
    \le C\theta_n^{a_0+b-l+2B_0}\le C\theta_n^{-2A_*}.
\]
Finally \eqref{eq:step} gives $|h_n|_{a_0+b}\le C\theta_n^{2b-A_*}$,
so $1+|u_n-th_n|_{a_0+b}\le C\theta_n^{B_0}$. The bilinear estimate
in \eqref{eq:tame} bounds the integral by
$C\theta_n^{B_0+4b-2A_*}$. With $\delta=A_*/2-B_0-4b>0$ we obtain
\[
 |e_{n+1}|_{a_0}\le C_*\theta_n^{-3A_*/2-\delta}
              = C_*\theta_n^{-\delta}\theta_{n+1}^{-A_*}.
\]
The constants $C_h,C_*$ depend only on the finitely many orders
fixed above and are uniform in $n$, $\theta_0\ge2$ and
$0<\tau\le\tau_*$. First choose $\theta_0$ so that the sum bound
is at most $1/2$ and $C_*\theta_0^{-\delta}\le1$. Then choose
$\tau$ small enough to start the induction. This is possible
since \eqref{eq:parity} and \eqref{eq:target} give
$|\F(0)|_{a_0}\le C_{\rm init}\tau^{1/4}$.

\smallskip
\noindent\emph{Smooth convergence.}
By \eqref{eq:step} the corrections are summable in order $a_0$.
For $k>a_0$ choose $m>k$ with
$\vartheta=(k-a_0)/(m-a_0)<(A_*-b)/(A_*-b+B_0)$.
By \eqref{eq:smooth} at equal orders and \eqref{eq:highgrowth},
$|h_n|_m\le C_m|V_n|_m\le C'_m\theta_n^{B_0}$. Interpolation gives
\[
 |h_n|_k\le C_{k,m}
       \theta_n^{-(A_*-b)(1-\vartheta)+B_0\vartheta}.
\]
The exponent is negative, so the corrections are summable in every
order with no further restriction on $\theta_0$ or $\tau$.
Thus $u_n$ converges smoothly to $u$ with $|u|_{a_0}\le1/2$.
Integrating $D\F$ on the segment from $u_n$ to $u$ gives
$|\F(u_n)-\F(u)|_0\le C|u_n-u|_b$, so $\F(u)=0$.
\end{proof}

\section{The images of the disks}\label{sec:conclusion}

\begin{proof}[Proof of Theorem~\ref{thm:main}]
For sufficiently small $\tau$, take the profile $u=(f,g)$ from
Proposition~\ref{prop:iteration}. We use the same $u$ for every
$s\in I$. Thus \eqref{eq:profiles} gives a single smooth curve
$\gamma$, an embedding since
$\|\gamma-\gamma_*\|_{C^1}\le C_R\tau^{p_1-3}$.
Both auxiliary coefficients vanish on $I$ by \eqref{eq:target}.

Write $\widehat X_s$ for the resulting map on $\overline D$.
By Lemma~\ref{lem:uniformest} its trace $\gamma(h)$ maps $\pr D$
homeomorphically onto $\Gamma=\operatorname{im}\gamma$, and its
only branch point is zero, of order two. The first coordinate of
$\widehat X_s(0)=\gamma(\tau^3s)$ is $\tau^3s$, so the image of
the branch point moves regularly and without repetition.

To distinguish the images we measure the displacement of an
interior patch. Choose $z_0\in D$ as in Lemma~\ref{lem:domain}
and put $x_0=X_*(z_0)$, $\nu=N_*(z_0)$. Let $\Pi$ be orthogonal
projection onto $\nu^\perp$. The map
\[
          (Y,z)\longmapsto\Pi(Y(z)-x_0),\qquad
          Y\in C^1(\overline D,\R^3),\quad z\in D ,
\]
has invertible $z$-derivative at $(X_*,z_0)$. By the implicit
function theorem, for all $Y$ sufficiently close to $X_*$ there
is a unique zero $z(Y)$ in a fixed neighborhood $U\Subset D$
of $z_0$. As $z_0$ is the only preimage of $x_0$ in $\overline D$,
\[
       \operatorname{dist}\big(x_0,X_*(\overline D\setminus U)\big)>0 .
\]
After shrinking the $C^1$ neighborhood, the ball about $x_0$ of
radius half this distance misses $Y(\overline D\setminus U)$
and contains $Y(z(Y))$. By \eqref{eq:low} and smooth dependence
of $X^0$ on $c=\tau^3s$, $\widehat X_s\to X_*$ in $C^1$ uniformly
in $s$ as $\tau\to0$. Thus in this fixed ball each image meets
the line $x_0+\R\nu$ exactly once, at
\[
       \widehat X_s(z_s)=x_0+\sigma(s)\nu,\qquad
       z_s=z(\widehat X_s).
\]
Both $z_s$ and $\sigma(s)$ are smooth by the implicit function
theorem applied to the smooth family.

Since $\F(u)$ vanishes on $I$, so does its $s$ derivative, including
at the endpoints by continuity. Equation~\eqref{eq:green} and
$m_c>0$ give $\mu=0$. At fixed $u$ the field $\pr_c X$ is harmonic
and infinitesimally conformal. Its boundary value is tangent to
$\Gamma$ because $\pr_c a_i=\tau^{-3}\pr_s a_i=0$.
Thus $N\cdot\pr_c X$ solves the Dirichlet Jacobi equation by
\eqref{eq:jacobi}. Simplicity and the definition of $m_c$ give
\[
         N\cdot\pr_s\widehat X_s=\tau^3 N\cdot\pr_c X
                                  =\tau^3m_c\psi .
\]
Differentiating the intersection identity and taking its scalar
product with $N(z_s)$ eliminates the tangential term
$\mathrm d\widehat X_s(z_s)z_s'$. We obtain
\begin{equation}\label{eq:height}
           \sigma'(s)=\frac{\tau^3m_c\psi(z_s)}
                               {\nu\cdot N(z_s)}>0 .
\end{equation}
Indeed $\psi>0$ in $D$, and $\nu\cdot N(z_s)$ is uniformly close
to one. The intersection heights are strictly increasing, so the
closed images are pairwise distinct.

Finally fix a conformal bijection $F:\D\to D$. By
Lemma~\ref{lem:uniform} it extends to a smooth diffeomorphism of
the closed disks. Set $X_s=\widehat X_s\circ F$ and
$p_0=F^{-1}(0)$. Since $F'(p_0)\ne0$, the order of the branch
point is unchanged. This proves the theorem.
\end{proof}

\begin{corollary}
For each disk in Theorem~\ref{thm:main} the Dirichlet quadratic
form on the parameter disk
\[
 Q_s(\phi)=\int_\D\big(|\nabla\phi|^2-|\nabla N_s|^2\phi^2\big),
             \qquad \phi\in H_0^1(\D),
\]
is nonnegative and its nullspace is spanned by
$N_s\cdot\pr_s X_s$. Here $N_s$ is the unit normal extended
across $p_0$.
\end{corollary}
\begin{proof}
On $D$ this follows from $\mu=0$, simplicity of the first
eigenvalue and $N\cdot\pr_s\widehat X_s=\tau^3m_c\psi$.
Both terms of the form are invariant under conformal change of
coordinates in dimension two. Indeed $N_s=N\circ F$ and
$|\nabla N_s|^2=|F'|^2(|\nabla N|^2\circ F)$, with the same
transformation law for the gradient of a scalar function.
Pullback by $F$ identifies the two zero-trace Sobolev spaces
and carries the normal velocity to $N_s\cdot\pr_s X_s$.
\end{proof}

\begin{remark}
All the disks have the same area, counted with multiplicity.
Writing $n_{\rm out}$ for the outward unit normal to $\pr\D$,
conformality, harmonicity and integration by parts give
\[
 \frac{d}{ds}\operatorname{Area}(X_s)
   =\frac{d}{ds}\frac12\int_\D|\nabla X_s|^2
   =\int_{\pr\D}\pr_{n_{\rm out}}X_s\cdot\pr_s X_s\dd\ell=0 .
\]
At a regular boundary point $\pr_s X_s$ is tangent to $\Gamma$
and $\pr_{n_{\rm out}}X_s$ is orthogonal to it. At $p_0$ the
latter vanishes.
\end{remark}

\vspace{5mm}
\noindent\textbf{Acknowledgements.} Yong Luo was supported by the National Natural Science Foundation of China (Grant Nos. 12671062, 12571055), Xueyuan Wan was supported by the National Key R\&D Program of China (Grant No.~2024YFA1013200) and the National Natural Science Foundation of China (Grant No.~12671100).
\vspace{2mm}

\noindent\textbf{AI Use Disclosure.} The authors gradually guided ChatGPT (OpenAI) to obtain the main conclusions of this paper and the initial proofs, and then guided ChatGPT to simplify and revise the proofs to their current form. We also used it as an aid in the final editing and writing of the article. The authors take responsibility for the correctness and content of the article.

\end{document}